\documentclass[11pt,a4paper]{article}

\usepackage[T1]{fontenc}
\usepackage[utf8]{inputenc}
\usepackage[a4paper,textwidth=148mm,textheight=218mm,centering]{geometry}
\usepackage{amsmath,amssymb,amsthm,mathtools}
\IfFileExists{newpxtext.sty}{%
	\usepackage{newpxtext,newpxmath}%
}{%
	\usepackage{mathpazo}
}
\usepackage{graphicx}
\usepackage{microtype}
\usepackage{xcolor}
\usepackage{etoolbox}
\IfFileExists{tracklang.sty}{\usepackage[en-US]{datetime2}}{}
\usepackage{hyperref}
\hypersetup{colorlinks=true,linkcolor=gray,citecolor=gray,urlcolor=gray}
\numberwithin{equation}{section}

\usepackage{indentfirst}

\newcommand{\address}[1]{%
    \AtEndDocument{%
        \par\bigskip
        \noindent{\small\scshape #1\par}%
    }%
}

\newcommand{\email}[1]{%
    \AtEndDocument{%
        \noindent{\small\textit{Email: }
        \texttt{#1}\par}%
    }%
}

\newcommand{\N}{\mathbb{N}}
\newcommand{\R}{\mathbb{R}}

\newcommand{\DC}{\mathrm{DC}}
\newcommand{\PL}{\mathrm{PL}}

\newcommand{\TOP}{\mathrm{Top}}
\newcommand{\clarke}{\partial_{\mathrm{C}}}

\DeclareMathOperator{\Conv}{Conv}
\DeclareMathOperator{\Ima}{Im}
\DeclareMathOperator{\id}{id}
\DeclareMathOperator{\pt}{pt}
\DeclareMathOperator{\Vol}{Vol}
\DeclareMathOperator{\spann}{span}
\DeclareMathOperator{\supp}{supp}
\DeclareMathOperator{\dist}{dist}

\newcommand{\res}[2]{\left.#1\right|_{#2}}
\newcommand{\step}[1]{\par\medskip\noindent\textbf{Step #1.}\enspace\ignorespaces}
\newcommand{\claim}[1]{\par\medskip\noindent\textbf{Claim #1.}\enspace\ignorespaces}
\numberwithin{equation}{section}

\theoremstyle{plain}
\newtheorem{theorem}{Theorem}[section]
\newtheorem{proposition}[theorem]{Proposition}
\newtheorem{lemma}[theorem]{Lemma}
\newtheorem{corollary}[theorem]{Corollary}

\theoremstyle{definition}
\newtheorem{definition}[theorem]{Definition}

\theoremstyle{remark}
\newtheorem{remark}[theorem]{Remark}

\AtBeginEnvironment{remark}{%
	\pushQED{\qed}}
\AtEndEnvironment{remark}{\popQED}

\title{On manifolds with delta-convex regularity}
\author{Boyu Zhang}
\address{Department of Mathematics, University of Maryland at College Park,\\ Maryland 20742, USA}
\email{bzh@umd.edu}
\date{}

\hypersetup{pdftitle={On manifolds with delta-convex regularity},pdfauthor={Boyu Zhang}}

\begin{document}
\maketitle

\begin{abstract}
	We say that a function $f$ on an open subset of $\R^n$ is
	\emph{delta-convex} (DC), if $f$ can be locally written as the difference of two
	convex functions. If $U$ and $V$ are open subsets of $\R^n$, we say
	that a homeomorphism $f\colon U\to V$ is bi-delta-convex (bi-DC),
	if both $f$ and $f^{-1}$ have DC coordinate functions.
	A \emph{bi-DC structure} on a topological manifold is defined to be an atlas whose transition maps are bi-DC homeomorphisms.
	Bi-DC manifolds arise naturally in the study of Alexandrov geometry.
	See, for example, the work of Perelman~\cite{Per95}.

	In this paper, we show that every bi-DC manifold admits a compatible piecewise
	linear (PL) structure that is unique up to bi-DC isotopy. We also show
	that the quotient simplicial set $\DC/\PL$ is contractible, where $\DC$ and $\PL$ denote the
	simplicial structure groups of stabilized bi-DC and PL microbundles, respectively.
\end{abstract}

\section{Introduction}\label{sec:introduction}

We say that a function $f$ on an open subset of $\R^n$ is
	\emph{delta-convex} (DC), if $f$ can be locally written as the difference of two
	convex functions. If $U$ and $V$ are open subsets of $\R^n$, we say
	that a homeomorphism $f\colon U\to V$ is bi-delta-convex (bi-DC)
	if both $f$ and $f^{-1}$ have DC coordinate functions.
	A \emph{bi-DC structure} on a topological manifold is defined to be an atlas whose transition maps are bi-DC homeomorphisms.
	
Bi-DC manifolds arise naturally in Alexandrov geometry.
Alexandrov geometry provides a generalization of the concept of sectional curvature bounds to geodesic metric spaces. 
Let $X$ be an $n$-dimensional Alexandrov space without boundary and
with curvature bounded below. 
Perelman showed that an open
subset $X^*\subset X$ containing all regular points of $X$
admits a natural bi-DC manifold structure
(\cite[\S 2.2 and~3]{Per95};
See also \cite{Kap07}). 
In \cite{Kap07}, Kapovitch commented that ``Despite the ease and naturality of its definition, ... the relationship between DC structures and classical geometric structures such as TOP, PL, smooth or Lipschitz is not at all understood.''

By definition, we immediately have
\[
	\text{PL structure}\ \Rightarrow\ \text{bi-DC structure}\ \Rightarrow\ \text{bi-Lipschitz structure}.
\]
In this paper, we show that bi-DC structures are equivalent to PL structures up to isotopy, in the following sense:
\begin{enumerate}
\item Every bi-DC manifold admits a compatible PL structure that is unique up to bi-DC isotopy. 
\item The simplicial set $\DC/\PL$ is contractible, where $\DC$ and $\PL$ denote the
structure groups of stabilized bi-DC and PL microbundles, respectively.
\end{enumerate}

The proof follows the classical handle-by-handle approximation argument as in Kirby--Siebenmann theory, with two additional major ingredients: 

First, we establish a generic transversality theory for DC maps. The concept of transversality is defined via the notion of Clarke differentials of Lipschitz functions. The key quantitative estimate in the proof of the DC-analogue of the Sard theorem (Proposition \ref{prop:generic-clarke}) is based on a Minkowski content bound from convex analysis (Proposition \ref{prop:minkowski-convex}; \cite{FuPokornyRataj2017}). There are also inverse function theorems for bi-Lipschitz and bi-DC maps (Propositions \ref{prop:clarke-inverse}, \ref{prop:dc-inverse}; \cite{Clarke1976, VeselyZajicek1989}). 

Second, similar to Kirby--Siebenmann theory, the case of index-4 handles requires special treatment. This is because $n=4$ is the only dimension where the ball $B^n$ may admit PL structures that are standard near the boundary but are not PL homeomorphic to the standard ball. This phenomenon causes the main difficulty of the present work. In Proposition \ref{prop:general-ball-emb}, we show that every PL manifold that is bi-DC homeomorphic to $B^4$ must be PL homeomorphic to $B^4$. The proof is based on an observation that every bi-DC homeomorphism has a tangent cone at every given point; therefore, it tends to map small star-shaped sets to star-shaped sets. We can make this observation quantitative and decompose the bi-DC homeomorphism into a union of maps between small star-shaped sets. Note that every star-shaped subset of $\R^4$ whose boundary is PL and transverse to radial rays must be PL homeomorphic to $B^4$. Proposition \ref{prop:general-ball-emb} is then proved by gluing small star-shaped balls together to control the PL topology of the original manifold. The strategy of this argument does not seem to have appeared in the literature before, and it yields a positive result in classifying the PL structures on a class of $4$-manifolds, which may be of independent interest. 

\subsection*{Acknowledgment} 
The results in this paper were discovered with substantial assistance from AI tools; the writing did not use any AI tools. This article is intended for inclusion in a personal collection of expository writings, which is available on my academic homepage under the tentative heading \emph{Reflections on Math at Hand}.

The author is partially supported by NSF grants DMS-2540516, DMS-2405271, and a travel grant from the Simons Foundation.
\section{Preliminaries and the statement of results}\label{sec:preliminaries}
Let $U$ be an open subset of $\R^n$. A function $f\colon U\to\R$ is called
\emph{delta-convex} (DC) if, for every $x\in U$, there exist a convex open neighborhood
$V_x$ of $x$ and convex functions $g,h$ on $V_x$ such that $f=g-h$ on $V_x$.
By convention, a function $u\colon V\to\R$ on a convex domain $V$ is called
\emph{convex} if, for all $x_1,x_2\in V$ and $t\in[0,1]$, we have
\[
	f(tx_1+(1-t)x_2)\le t f(x_1)+(1-t)f(x_2).
\]
Note that a convex function is always locally Lipschitz, so every delta-convex function is locally Lipschitz. If $f$ is a function defined on a closed subset of $\R^n$, we say that $f$ is DC if $f$ can be extended to a DC function on an open neighborhood of the domain. 

Although we defined delta-convexity locally, the definition implies
a global regularity property. In the following, we write $V\Subset U$ if $U,V$
are open subsets of $\R^n$ and $\overline V$ is a compact subset of $U$.

\begin{lemma}\label{lem:global-dc}
	Suppose $U$ is an open subset of $\R^n$ and $f\colon U\to\R$ is delta-convex.
	Let $V\Subset U$ be a convex open subset.
	Then there exist convex functions $g,h$ on $V$ such that $f=g-h$ on $V$.
\end{lemma}

Before starting the proof of Lemma \ref{lem:global-dc}, we recall the following property of convex functions. Throughout this paper, a \emph{linear function} on $\R^n$ refers to a function of the form $\sum_i a_i x_i +b$, where $a_i,b\in \R$. By a standard property of convex functions (see, for example, \cite[Theorem~23.4]{Roc70}), if a function $g$ is convex on a convex
	neighborhood $V_0$ of $x_0$, then there exists a linear function $s$ such that
	\[
		s(x_0)=g(x_0),\qquad s(x)\le g(x)\quad\text{for all }x\in V_0.
	\]
	We will call such a linear function $s$ a \emph{supporting linear function}
	of $g$ at $x_0$. Then $g$ equals the supremum of all its supporting
	linear functions.

	If $V'_0\Subset V_0$, and if $g$ is a convex function on $V_0$, then the supporting linear functions at all $x\in V'_0$
	have uniformly bounded coefficients \cite[Theorem~24.7]{Roc70}.
	Therefore, taking the supremum of all supporting linear functions of $g$ at points in $V'_0$
	yields a convex function
	$\widetilde g\colon \R^n\to\R$
	such that $\widetilde g=g$ on $V_0'$.

\begin{proof}[Proof of Lemma \ref{lem:global-dc}]
	
	For each $x\in U$, by assumption, there exist convex neighborhoods
	$V'_x\Subset V_x$ of $x$ and convex functions $g^{(x)},h^{(x)}$ on $V_x$
	such that $f=g^{(x)}-h^{(x)}$ on $V_x$.
	By the preceding construction, there exists a convex function
	$\widetilde h^{(x)}$ defined on $\R^n$ such that
	$\widetilde h^{(x)}=h^{(x)}$ on $V'_x$. Since $V\Subset U$, there exists a
	finite collection of points $x_1,\ldots,x_k\in U$ such that $\{V_{x_i}'\}_i$ covers $V$.
	Let
	\[
		h=\sum_{1\le i\le k}\widetilde h^{(x_i)}.
	\]
	Then $h+f$ is convex on every $V'_x$, so by a standard property of convex functions (see, for example, \cite[Ch.~I, \S4, Prop.~9, Cor.~2]{Bourbaki04}), it is convex on $V$.
\end{proof}

Suppose $U\subset\R^n$ and $V\subset\R^m$ are open sets. We say that a map
$f\colon U\to V$ is delta-convex (DC) if all coordinate functions of $f$ are DC.
If $U,V\subset\R^n$ are open subsets and $f\colon U\to V$ is a homeomorphism,
we say that $f$ is \emph{bi-DC} if both $f$ and $f^{-1}$ are DC.

The next lemma shows that the collection of bi-DC homeomorphisms defines a \emph{pseudogroup}, so we may use it to define a category of manifolds. 

\begin{lemma}\label{lem:pseudogroup}
	Suppose $f\colon U\to V$ is a homeomorphism between open subsets of $\R^n$.
	\begin{enumerate}
		\renewcommand{\labelenumi}{(\arabic{enumi})}
		\item\label{itm:locality} Suppose the $U_\alpha$ are open subsets of $U$ with $U=\bigcup_\alpha U_\alpha$.
		Then $f$ is bi-DC if and only if $\res{f}{U_\alpha}\colon U_\alpha\to f(U_\alpha)$
		is bi-DC for all $\alpha$.
		\item\label{itm:inverse} $f$ is bi-DC if and only if $f^{-1}$ is bi-DC.
		\item\label{itm:composition} If $f\colon U\to V$, $g\colon V\to W$ are bi-DC homeomorphisms, then
		$g\circ f$ is a bi-DC homeomorphism.
	\end{enumerate}
\end{lemma}

\begin{proof}
	Statements~(\ref{itm:locality}) and~(\ref{itm:inverse}) are immediate from the definitions.
	For~(\ref{itm:composition}), we only need to prove that $g\circ f$ is DC. The DC regularity for
	$(g\circ f)^{-1}$ then follows by applying the same result to the composition of $f^{-1}$ and $g^{-1}$.

	We first show that if $\varphi$ is a convex function on a convex open subset
	$V'\subset V$, then $\varphi\circ f$ is DC on $f^{-1}(V')$.
	To simplify notation, we may shrink $U$ and $V$ and assume without loss
	of generality that $V'=V$.

	After further shrinking $V$, we may assume that the supporting linear functions
	of $\varphi$ on $V$ have bounded coefficients. Let $\{s_\alpha\}$ denote the
	collection of all supporting linear functions of $\varphi$ on $V$.
	Then $\varphi=\sup_\alpha s_\alpha$ on $V$.

	Let $f^{(1)},\dots,f^{(n)}\colon U\to\R$ be the coordinate functions of
	$f\colon U\to V$. For every $x\in U$, there exist a convex neighborhood
	$U_x\subset U$ of $x$ and convex functions $g^{(i)},h^{(i)}$ $(i=1,\dots,n)$ on $U_x$ such that
	\[
		f^{(i)}=g^{(i)}-h^{(i)}\quad\text{on }U_x.
	\]
	Let $G=\sum(g^{(i)}+h^{(i)})$.
	Then $G$ is a convex function on $U_x$, and it has the property that if $s$
	is a linear function with $|\nabla s|\le 1$, then $s\circ f+G$ is convex
	on $U_x$.

	Let $r=\sup_\alpha|\nabla s_\alpha|$. Then we have
	\[
			rG+\varphi\circ f
			=rG+\left(\sup_\alpha s_\alpha\circ f\right)=\sup_\alpha\left(s_\alpha\circ f+rG\right).
	\]
	Since the supremum of a collection of convex functions is always convex, we
	conclude that $rG+\varphi\circ f$ is convex on $U_x$. So $\varphi\circ f$ is DC on a
	neighborhood of $x$. Since this property holds for every $x$ in $U$, we
	conclude that $\varphi\circ f$ is DC on $U$.

	Now we can show that $g\circ f$ is DC. Let $s\colon W\to\R$ be a linear function.
	We need to show that $s\circ g\circ f$ is always DC. Since $g$ is DC, we know that
	$s\circ g$ is DC. Write $s\circ g$ locally as $\varphi-\psi$, with $\varphi,\psi$
	both convex functions. Then the previous arguments show that $\varphi\circ f$ and
	$\psi\circ f$ are both DC. Therefore, $s\circ g\circ f$ is DC.
\end{proof}

As a consequence of Lemma~\ref{lem:pseudogroup}, we have a well-defined notion of bi-DC manifolds
and DC maps between them. We may compare the class of bi-DC manifolds with the classical concepts of PL manifolds and bi-Lipschitz manifolds. By definition, a PL manifold is a manifold with a chart whose transition maps are PL, and a bi-Lipschitz manifold is a manifold with a chart whose transition maps and inverses are Lipschitz. 
It is clear that every PL chart is bi-DC, and every bi-DC chart is bi-Lipschitz.
Therefore,
\[
	\text{PL structure}\ \Rightarrow\ \text{bi-DC structure}\ \Rightarrow\ \text{bi-Lipschitz structure}.
\]

The main results of this paper show that bi-DC structures are
equivalent to PL structures up to isotopy. More precisely, we have the following theorem.

\begin{theorem}\label{thm:pl-structure}
	Every bi-DC manifold admits a compatible PL structure. Moreover, suppose $f:M\to N$ is a bi-DC homeomorphism between PL manifolds, and suppose $U\subset M$ is an open subset where $f$ is PL, and let $U'\Subset U$. Then for every $\epsilon>0$, there exists an $\epsilon$-bi-DC isotopy of $f$ fixing $U'$ that turns $f$ into a PL homeomorphism. 
\end{theorem}

Here, if $M$ is a DC manifold, a \emph{bi-DC isotopy} between $f:M\to N$ and $f':M\to N$ is a bi-DC homeomorphism
$F\colon I\times M\to I\times N$ that preserves the $I$-coordinate, such that $F(0,x)=(0,f(x))$, and $F(1,x)=(0,f'(x))$ for all $x\in M$. The isotopy $F$ is called an \emph{$\epsilon$-isotopy} if the diameter of the projection of $F(I\times \pt)$ to $N$ is always less than $\epsilon$. The isotopy is said to \emph{fix $U'$} if $F(t,u)$ is independent of $t\in [0,1]$ for every given $u\in U'$. If the isotopy fixes $U'$, we also say that it is \emph{supported on $M\setminus U'$}.

We can also compare the structure groups of bi-DC and PL microbundles. Let $\DC(n)$ be the simplicial group of the germs of bi-DC homeomorphisms of
$\R^n$ near the origin. Its $k$-simplices are given by
bi-DC homeomorphisms $f: U\to V$, where $U$, $V$ are an open neighborhoods of $\Delta^k\times \{0\}$ in $\Delta^k\times\R^n$, and $f$ is required to preserve the $\Delta^k$-coordinates and fix $\Delta^k\times\{0\}$ pointwise. Two maps $f_1$ and $f_2$ define the same simplex if they are equal on an open neighborhood of $\Delta^k\times \{0\}$.
This is analogous to the classical definitions of $\PL(n)$ and $\TOP(n)$.
Let $\DC$ denote the colimit of $\DC(n)$ under stabilization,
analogous to the classical definitions of $\PL$ and $\TOP$.
Then we have the following theorem.

\begin{theorem}\label{thm:pl-dc}
	The inclusion $\PL\to\DC$ is a weak homotopy equivalence.
\end{theorem}

\begin{remark}
Since $PL\to DC\to DC/PL$ is a Kan fibration and all three spaces are Kan fibrant, Theorem \ref{thm:pl-dc} is equivalent to the statement that $DC/PL$ is contractible, which is also equivalent to the statement that $\PL\to\DC$ is a (strong) homotopy equivalence. 
\end{remark}

\section{Local regularization}\label{sec:local-regularization}

In this section, we explain how classical arguments reduce
Theorems~\ref{thm:pl-structure} and~\ref{thm:pl-dc} to the existence of a class of isotopies for homeomorphisms between
open subsets of $\R^n$.  In fact, both Theorems \ref{thm:pl-structure} and \ref{thm:pl-dc}
follow from the next local regularization theorem.

\begin{theorem}\label{thm:local-smoothing}
	Suppose $f\colon U\to\R^n$ is a bi-DC embedding of an open set
	$U\subset\R^n$ into $\R^n$, and suppose $A',A,B',B$ are open subsets
	of $U$ such that $A'\Subset A$ and $B'\Subset B$. Suppose $f$ is PL
	on $B$. Then there exists a bi-DC isotopy of $f$ supported in $A$ and fixing $B'$, such that
	the resulting embedding is PL on $A'$.
\end{theorem}

\begin{remark}\label{rem:adjusting-charts}
	Theorem~\ref{thm:pl-structure} follows from
	Theorem~\ref{thm:local-smoothing} by a standard argument that adjusts
	the charts using isotopies produced by Theorem~\ref{thm:local-smoothing}. See, for example, \cite[\S 4]{ClassicSmoothing}.
	A detailed exposition of the argument is given by \cite[\S 3.1, Theorems~3.2 and~3.3]{CGZ26}.
	The argument in \cite{CGZ26} is stated for different categories of
	manifolds, but it applies verbatim to any pair of regularity conditions
	on manifolds for which one condition is stronger than the other.
\end{remark}

	The proof of Theorem~\ref{thm:pl-dc} from
	Theorem~\ref{thm:local-smoothing} is also standard. We give a complete
	proof here for lack of a direct reference.
In the following, we use $B^i$ to denote the closed $i$-ball. We will view $B^i$ as a PL manifold that is contained in the PL manifold $\R^n$. This can be achieved by either perturbing the embedding of $B^i$ in $\R^n$ or perturbing the standard PL structure of $\R^n$ by an isotopy. 

\begin{proof}[Proof of Theorem~\ref{thm:pl-dc} assuming Theorem~\ref{thm:local-smoothing}]
	We first show that $\pi_i\PL\to\pi_i\DC$ is injective. Suppose $U$ is an open neighborhood of $0\in \R^k$ and
	\[
		f\colon B^{i+1}\times U\to B^{i+1}\times\R^k
	\]
	is a bi-DC embedding that preserves the $B^{i+1}$-coordinates, fixes $B^{i+1}\times \{0\}$ pointwise,
	and is PL on the boundary of $B^{i+1}$.
	We show that $\res{f}{\partial B^{i+1}\times\R^k}$ is trivial in
	$\pi_i\PL$.

	Let $r\colon\R^{i+1}\to B^{i+1}$ be a PL retraction. Let
	\[
		\widetilde f\colon\R^{i+1}\times U
		\to\R^{i+1}\times\R^k
	\]
	be defined by
	\[
		\widetilde f(a,x)=\bigl(a,\pi_{\R^k} f(r(a),x)\bigr),
	\]
	where $\pi_{\R^k}\colon\R^{i+1}\times\R^k\to\R^k$ is the projection onto
	the second component. Then $\widetilde f$ is an extension of $f$ that
	is PL on $\overline{\R^{i+1}\setminus B^{i+1}}$.
	Intuitively, $\widetilde f$ is the $\R^{i+1}$-family of embeddings of $U$ in $\R^k$, where the embedding at $a\in\R^{i+1}$ is given by $f(r(a),-)$.

	By enlarging $B^{i+1}$ in $\R^{i+1}$ via a PL isotopy, we may assume without loss of
	generality that $\widetilde f$ is PL on
	\[
		\nu\bigl(\overline{\R^{i+1}\setminus B^{i+1}}\bigr)\times U,
	\]
	where $\nu(\R^{i+1}\setminus B^{i+1})$ denotes an open neighborhood of
	$\overline{\R^{i+1}\setminus B^{i+1}}$.
    
	We consider another family of embeddings
	\begin{equation}\label{eqn:stabilize-family}
		\begin{aligned}
			g\colon\R^{i+1}\times(\R^{i+1}\times U)
			&\to\R^{i+1}\times(\R^{i+1}\times \R^{k}),\\
			(a,(b,x))&\mapsto
			\bigl(a,\widetilde f(a+b,x)-(a,0)\bigr),
		\end{aligned}
	\end{equation}
	where $b\in\R^{i+1}$ and $x\in\R^k$.
	This is the family obtained from $\widetilde f$ in which, for each
	$a\in\R^{i+1}$, the embedding at parameter $a$ is the map
	$\R^{i+1}\times U\to\R^{i+1+k}$ given by $\widetilde f$ itself while shifting
	$(a,0)$ to the origin.

	The restriction $\res{g}{\partial B^{i+1}\times(\R^{i+1}\times U)}$ has a
	PL germ near $\partial B^{i+1}\times\{0\}$, so
	$\res{g}{\partial B^{i+1}\times(\R^{i+1}\times U)}$ defines an element of
	$\pi_i\PL$. This is the same as the element represented by
	$\res{f}{\partial B^{i+1}\times\R^k}$, because the following map
	\[
		\begin{aligned}
			[0,1]\times\R^{i+1}\times(\R^{i+1}\times U)
			&\to \R^{i+1}\times(\R^{i+1}\times \R^{k}),\\
			(t,a,(b,x))&\mapsto
			\bigl(a,(b, \pi_{\R^k}\circ \widetilde f(a+tb,x))\bigr)
		\end{aligned}
	\]
	gives a homotopy between $\res{g}{\partial B^{i+1}\times\R^{i+1+k}}$
	and the stabilization of $\res{f}{\partial B^{i+1}\times\R^k}$ as
	maps from $S^i$ to $\PL(i+1+k)$. By
	Theorem~\ref{thm:local-smoothing}, the map $\widetilde{f}$ can be bi-DC isotoped
	relative to a neighborhood of $\partial B^{i+1}\times\{0\}$
	so that it is PL on a neighborhood of $B^{i+1}\times\{0\}$.
	This induces an isotopy from $\res{g}{B^{i+1}\times \R^{i+1+k}}$ to a PL family of germs by plugging in the isotopy of $\widetilde{f}$ to \eqref{eqn:stabilize-family}. Therefore, $\res{g}{\partial B^{i+1}\times\R^{i+1+k}}$ is trivial in $\pi_i\PL$.

	We now prove surjectivity. Suppose
	\[
		f\colon B^{i+1}\times\R^k\to B^{i+1}\times\R^k
	\]
	represents a map $B^{i+1}\to\DC(k)$ and equals the identity on
	$\partial B^{i+1}\times\R^k$. After an isotopy, we may assume that
	$f=\id$ on $\nu(\partial B^{i+1})\times\R^k$, where
	$\nu(\partial B^{i+1})$ is an open neighborhood of $\partial B^{i+1}$
	in $B^{i+1}$. The previous argument then shows that, after stabilization,
	$f$ is homotopic to a map $B^{i+1}\to\PL(i+1+k)$, and the homotopy preserves a neighborhood of $\partial B^{i+1}$.
	This shows that the map $\pi_i\PL\to\pi_i\DC$ is surjective.
\end{proof}

We observe that the Alexander trick applies in the bi-DC category.

\begin{proposition}\label{prop:alexander}
	Suppose $f\colon B^k\to B^k$ is a bi-DC homeomorphism that equals
	$\id$ on a neighborhood of $\partial B^k$. Then $f$ is bi-DC isotopic
	to the identity via an isotopy that is compactly supported in the interior of
	$B^k$.
\end{proposition}

\begin{proof}
	Let $\widetilde f$ be the extension of $f$ to $\R^k$ by the identity.
	Define
	\[
		\begin{aligned}
			F\colon [0,1]\times\R^k&\to [0,1]\times\R^k,\\
			(t,x)&\mapsto
			\left(t,t\widetilde f\left(\frac{x}{t}\right)\right).
		\end{aligned}
	\]
	We need to show that $F$ is bi-DC. In fact, we only need to show that
	$F$ is DC, since the DC-regularity of $F^{-1}$ will then follow by applying the result to $f^{-1}$.

	Let $\widetilde f^{(1)},\ldots,\widetilde f^{(k)}$ be the coordinate
	functions of $\widetilde f$. Since $\widetilde{f}$ is linear outside a compact set, each $\widetilde f^{(i)}$ can be
	written as $g^{(i)}-h^{(i)}$, where
	\[
		g^{(i)}=\sup_\alpha s_\alpha,
	\]
	and $\{s_\alpha\}$ is a collection of supporting linear functions of $g^{(i)}$ with bounded
	coefficients; and the same property holds for $h^{(i)}$. Define
	\[
		G^{(i)}(t,x)=\sup_\alpha\left(t\,s_\alpha\left(\frac{x}{t}\right)\right),
	\]
    where the value of $G^{(i)}(t,x)$ at $t=0$ is defined by continuous extension.
	Then $G^{(i)}$ is the supremum of a collection of linear functions, so it is a convex function on $[0,1]\times\R^k$.
	Define $H^{(i)}$ similarly. Then the $i$-th coordinate of the
	$\R^k$-component of $F$ is equal to $G^{(i)}-H^{(i)}$, which is a DC
	function.
\end{proof}

Consequently, Theorem~\ref{thm:local-smoothing} will follow from the next handle regularization theorem.

\begin{theorem}[Handle regularization]\label{thm:handle-smoothing}
	Suppose $f\colon B^i\times B^k\to\R^{i+k}$ is a bi-DC embedding that
	is PL on a neighborhood of $B^i\times\partial B^k$. Then there exists
	a bi-DC embedding $g\colon B^i\times B^k\to\R^{i+k}$ such that $f=g$
	on a neighborhood of $\partial(B^i\times B^k)$ and $g$ is PL on a
	neighborhood of $\{0\}\times B^k$.
\end{theorem}

\begin{proof}[Proof of Theorem~\ref{thm:local-smoothing} assuming Theorem~\ref{thm:handle-smoothing}]
	The argument is again standard; see, for example,
	\cite[\S 4.4.1, proof of Theorem~3.4 from Theorem~4.11]{CGZ26}.
	By Proposition~\ref{prop:alexander}, the maps $f$ and $g$ in
	Theorem~\ref{thm:handle-smoothing} are bi-DC isotopic relative to a
	neighborhood of $\partial(B^i\times B^k)$.

	Let $A,A',B,B',U$ be as in the statement of
	Theorem~\ref{thm:local-smoothing}. Take a finite (linear) simplicial
	complex $C$ in $U$ that covers $A'$ and is contained in $A$. Let $H$
	be a handlebody in $A$ that covers $C$, where each $i$-cell of $C$ gives rise
	to an $i$-handle attachment. We may assume that the maximum radius of
	the handles is sufficiently small that every handle intersecting $B'$
	is contained in a subhandlebody of $H$ that is contained in $B$.

	Applying Theorem~\ref{thm:handle-smoothing} to the handles in $H$
	in order of index, we obtain an isotopy of $f$ supported in $H$
	such that the resulting embedding is PL on $C$. We may require that the isotopy on a handle
	be trivial if the handle is contained in a handlebody that is contained in $B$. Under this requirement,
	the resulting isotopy fixes $B'$.
\end{proof}

The rest of the paper is devoted to the proof of Theorem \ref{thm:handle-smoothing}. 
\section{Analytic properties of DC functions}\label{sec:analytic-properties}

To prove Theorem~\ref{thm:handle-smoothing}, we will develop a
transversality theory for DC maps so that we can perturb the handles. This
will be the task of Sections~\ref{sec:analytic-properties}
and~\ref{sec:transversality}. In Section~\ref{sec:analytic-properties},
we will establish general properties of the differentials of DC functions.
Many results in this section are classical or follow directly from classical
results, but we give a self-contained exposition here for the reader's
convenience. In Section~\ref{sec:transversality}, we will establish the 
transversality theory for DC maps.

\subsection{The Clarke differential}\label{subsec:clarke}
Since DC functions are Lipschitz, by the Rademacher theorem, they are almost everywhere differentiable. The \emph{Clarke differential} generalizes the differential operator to all points in the domain of a Lipschitz function. This section reviews the basic properties of the Clarke differential and its relations with convex and DC functions. 

\begin{definition}\label{def:subdifferential}
Suppose $f: U \to \R$ is a convex function on a convex open subset of $\R^n$. For each $x\in U$, the \emph{subdifferential} of $f$ at $x$ is defined to be the subset of $(\R^n)^*$ consisting of all possible values of $ds$, where $s$ is a supporting linear function of $f$ at $x$.
\end{definition}

It is clear that the subdifferential of a convex function is a compact convex subset of $(\R^n)^*$. We will often identify $\R^n$ with $(\R^n)^*$ via the Euclidean metric and view the subdifferential as a subset of $\R^n$.

\begin{definition}\label{def:clarke}
Suppose $f:U\to \R$ is a Lipschitz function on an open subset of $\R^n$. At $x\in U$, the \emph{Clarke differential} $\clarke f(x)$ is defined to be the convex hull of the set of all possible values of 
\[
\lim_{n\to \infty} df(x_n),
\]
where $\{x_n\}$ is a sequence that converge to $x$ such that $f$ is differentiable at all $x_n$ and $\{df(x_n)\}$ is convergent.
\end{definition}

\begin{remark}
By definition, $\clarke f(x)$ is a compact convex subset of $(\R^n)^*$. Note that at a point where $f$ is differentiable, the Clarke differential may still contain more than one element. For example, let $U=\R$ and define $f(x) = x^2 \sin(1/x)$ when $x\neq 0$, and $f(x) = 0$ when $x=0$. Then $f$ is a locally Lipschitz function that is differentiable at $x=0$, but the Clarke differential of $f$ at $x=0$ is an interval. 
\end{remark}

\begin{remark}\label{rmk:semi-continuity-clarke}
    The Clarke differential satisfies the following semi-continuity property: Suppose $x_i\to x$ and $p_i\in \clarke f(x_i)$, if $p_i$ converges, then the limit is in $\clarke f(x)$. 
\end{remark}

The next lemma shows that in the definition of the Clarke differential, we may replace the set of all differential points of $f$ with any of its subsets with full measure. 
\begin{lemma}\label{lem:clarke-define-with-subset}
    Suppose $f:U\to \R$ is a Lipschitz function on an open subset of $\R^n$. Let $A\subset U$ be the set where $f$ is differentiable, and let $A'\subset A$ be a subset of full measure. Then, for each $x\in U$, the Clarke differential
 $\clarke f(x)$ equals the convex hull of the set of all possible values of 
\[
\lim_{n\to \infty} df(x_n),
\]
where $\{x_n\}$ is a sequences that converge to $x$ such that $x_n\in A'$ for all $n$ and $\{df(x_n)\}$ is convergent.
\end{lemma}

\begin{proof}
Recall that Lipschitz functions on $\R$ satisfy the usual Newton-Leibniz formula. Therefore, for $x\in A$, letting $I_d(x)$ denote the cube with edge length $d$ centered at $x$, we have 
\[
\frac{\partial}{\partial x_i} f(x) = \lim_{d\to 0}\frac{ \int_{I_d(x)\cap A} \frac{\partial}{\partial x_i} f(y)\, dy}{\Vol(I_d(x))}.
\]
Hence 
\begin{equation}
\label{eqn:df-average-limit-A'}
df(x) = \lim_{d\to 0}\frac{ \int_{I_d(x)\cap A'} df(y)\, dy}{\Vol(I_d(x))}.
\end{equation}

Let $\clarke^{A'} f(x)$ denote the convex hull of all possible limits 
\[
\lim_{n\to \infty} df(x_n)
\]
where $x_n\to x$ and $x_n\in A'$. Then it is clear that  $\clarke^{A'} f(x)\subset \clarke^{A} f(x)$. To prove the reversed inclusion, we use an argument by contradiction. Assume $p_0\in \clarke^{A} f(x)\setminus \clarke^{A'} f(x)$. Then there exist $v\in \R^n, \epsilon >0$ such that $\langle v,p_0\rangle <0$ and $\langle v,p\rangle \ge \epsilon$ for all $p\in \clarke^{A'} f(x)$. Hence there exists $\delta>0$ such that $\langle v,p\rangle \ge \epsilon/2$ for all $p = df(y)$ with $|x-y|<\delta$ and $y\in A'$. Therefore, by \eqref{eqn:df-average-limit-A'}, we know that $\langle v,p\rangle \ge \epsilon/2$ for all $p = df(y)$ with $|x-y|<\delta$ and $y\in A$. This implies $\langle v,p_0\rangle \ge \epsilon/2$, which yields a contradiction. 
\end{proof}

As an immediate corollary, we have
\begin{lemma}\label{lem:sum-clarke-diff}
    If $f,g$ are Lipschitz functions, then $\clarke(f\pm g)\subset \clarke f \pm \clarke g$. 
\end{lemma}
\begin{proof}
    Let $A$ be the set where both $f$ and $g$ are differentiable. Then by Lemma \ref{lem:clarke-define-with-subset}, the Clarke differentials of $f\pm g$, $f$, $g$ can all be defined using limits of points in $A$. Hence the result follows. 
\end{proof}

Now we show that the Clarke differential coincides with the subdifferential for convex functions.

\begin{lemma}\label{lem:clarke-convex}
Suppose $f$ is a convex function. Then the subdifferential of $f$ coincides with the Clarke differential.
\end{lemma}
\begin{proof}
    We first show that the Clarke differential is included in the subdifferential. Suppose $x_n$ is a sequence that converges to $x$, such that $df(x_n)$ converges to $p$, and $x_n$ are differentiable points of $f$. Then for each $x_n$, the function $f$ admits a unique supporting linear function $s_n$ with slope given by $df(x_n)$. After passing to a subsequence, the functions $s_n$ converge to a function $s$, which is a supporting linear function of $f$ at $x$ with slope given by $p$. Therefore, $p$ is in the subdifferential of $f$.

    Now we show that the subdifferential is included in the Clarke differential. 
    We use an argument by contradiction. Suppose there exists a supporting linear function $s$ at $x$ with $ds=p_0$, such that $p_0$ is not in the Clarke differential of $f$ at $x$. Then there exist $v\in \R^n$ and $\epsilon>0$ such that $\langle v,p_0\rangle <0$ and $\langle v,p\rangle \ge \epsilon$ for all $p\in \clarke f(x)$.   Let $A$ be the set where $f$ is differentiable. Then there exists $\delta>0$ such that $\langle v,p\rangle \ge \epsilon/2$ for all $p = df(y)$ with $|x-y|<\delta$ and $y\in A$. To simplify notation, we shrink the domain and assume that 
    \begin{equation}\label{eqn:inner-prod-lower-bound}
    \langle v,p\rangle \ge \epsilon/2
    \end{equation}
    for all $p = df(y)$ with $y\in A$. 
    
   For each $y\in A$, let $s_y$ be the unique supporting linear function of $f$ at $y$. 
   We may further shrink the domain so that the coefficients of $\{s_y\}_{y\in A}$ form a bounded set. 
   Then $\sup_{y\in A} s_y$ is a convex function defined on $\R^n$ that equals $f$ on a dense subset of the domain of $f$, so $\sup_{y\in A} s_y = f$ on the domain of $f$. Since $s$ is a supporting function of $f$ at $x$, we have 
   \begin{equation}
   \label{eqn:compare-clarke-subdiff-using-supp}
    s \le \sup_{y\in A} s_y.
   \end{equation}
   Note that the right-hand side of \eqref{eqn:compare-clarke-subdiff-using-supp} is a convex function on $\R^n$, so \eqref{eqn:compare-clarke-subdiff-using-supp} not only holds on the domain of $f$, but also on all of $\R^n$. Plugging in \eqref{eqn:compare-clarke-subdiff-using-supp} with $-rv$ for $r\gg 1$ yields a contradiction with \eqref{eqn:inner-prod-lower-bound} and the condition that $\langle v,p_0\rangle <0$.
\end{proof}

We also have the following result.

\begin{lemma}\label{lem:dc-operations}
Suppose $f, g$ are DC functions defined on an open domain $U$. Then  
\begin{enumerate}
\item $f\pm g$, $\min\{f,g\}$, $\max\{f,g\}$ are all DC functions.
 \item $\clarke(f\pm g)\subset \clarke f \pm \clarke g$,
 \item $\clarke \max\{f,g\},\,\clarke \min\{f,g\}\subset \Conv \{\clarke f , \clarke g\}$.  
\end{enumerate}
\end{lemma}

Here, $\Conv\{-\}$ denotes taking the convex hull.

\begin{proof}
    The fact that $f\pm g$, $\min\{f,g\}$, $\max\{f,g\}$ are all DC functions follows from the fact that compositions of DC maps are DC maps (Lemma \ref{lem:pseudogroup}) and the observation that the maps $\R^2\to \R$ that take $(x,y)$ to $x\pm y$, $\min\{x,y\}$, $\max\{x,y\}$ are all DC maps. The second statement is a special case of Lemma \ref{lem:sum-clarke-diff}. The third statement follows from the observation that at a point where $\clarke \max\{f,g\}$, $\clarke \min\{f,g\}$, $f$, $g$ are all differentiable, the differentials of $\clarke \max\{f,g\}$, $\clarke \min\{f,g\}$ are equal to $df$ or $dg$; hence the desired statement follows from Lemma \ref{lem:clarke-define-with-subset}.
\end{proof}

When $f$, $g$, are both convex, we have the following result.

\begin{lemma}\label{lem:max-sum-convex-clarke}
    Suppose $f$, $g$ are convex functions on the same domain. Then
    \begin{enumerate}
    \item $\clarke (f+g) = \clarke f + \clarke g.$
        \item     If $f(x) = g(x)$, then
    \[
\clarke \max\{f,g\} (x) = \Conv \{\clarke f(x) , \clarke g(x)\}.
    \]
    \end{enumerate}

\end{lemma}

\begin{proof}
For the first statement, the inclusion $\clarke (f+g) \subset  \clarke f + \clarke g$ is proved in Lemma \ref{lem:dc-operations}. To prove the other direction, note that the sum of supporting linear functions of $f$ and $g$ at $x$ yields a supporting linear function of $f+g$ at $x$, and 
invoke Lemma \ref{lem:clarke-convex}.

For the second statement,
the inclusion $\clarke \max\{f,g\} (x) \subset \Conv \{\clarke f(x) , \clarke g(x)\}$ is proved in Lemma \ref{lem:dc-operations}. The other direction follows from Lemma \ref{lem:clarke-convex} and the observation that every supporting linear function at $x$ of $f$ or $g$ is also a supporting function of $\max\{f,g\}$. 
\end{proof}

We also introduce the Clarke differential for maps to $\R^m$.
\begin{definition}
Suppose $U\subset \R^n$ is an open set. 
If $f:U\to \R^m$ is a Lipschitz map to $\R^m$, the \emph{Clarke's generalized Jacobian} of $f$ is defined to be the convex hull of the set of all possible values of 
\[
\lim_{n\to \infty} df(x_n),
\]
where $\{x_n\}$ is a sequence that converges to $x$ such that $f$ is differentiable at all $x_n$ and $\{df(x_n)\}$ is convergent.
\end{definition}

The generalized Jacobian satisfies the same semi-continuity property described by Remark \ref{rmk:semi-continuity-clarke}. 

\subsection{Inverse function theorems}\label{subsec:inverse-function}

In this subsection, we review the inverse function theorems for Lipschitz and DC maps.

\begin{proposition}[\cite{Clarke1976}]\label{prop:clarke-inverse}
Suppose $U$ is an open subset of $\R^n$, 
and $f\colon U\to\R^n$ is a Lipschitz embedding such that the eigenvalues of its generalized Jacobian are uniformly bounded away from zero. Then $f^{-1}$ is locally Lipschitz.
\end{proposition}

\begin{proof}
    Let $x\in U$ and let $J_Cf$ denote the generalized Jacobian of $f$. Then there exists $\epsilon>0$ such that the following property holds: for each unit vector $v\in \R^n$, there exists $w\in S^n$ depending on $v$ such that $\langle q(v), w\rangle\ge \epsilon$  for every $q\in J_Cf(x)$. By the semi-continuity of the generalized Jacobian, there exists $\delta>0$ such that for all $y$ in the $\delta$-neighborhood of $f$ and $q\in J_Cf(y)$, we have $\langle q(v), w\rangle\ge \epsilon/2$. Since Lipschitz functions on $\R$ satisfy the Newton-Leibniz formula, we obtain 
    \[
    \frac{1}{\Vol (B_x(r))}\int_{y\in B_x(r)}\langle f(y+tv) - f(y), w\rangle \,dy \ge t\cdot \epsilon/2 \quad \text{ for all } t,r\in (0,\delta/2],
    \]
    where $B_x(r)$ denotes the closed ball centered at $x$ with radius $r$.
    Taking $r\to 0+$, we have 
    \[
   \langle f(y+tv) - f(y), w\rangle  \ge t\cdot \epsilon/2 \quad \text{ for all } t\in (0,\delta/2],
    \]
     so $|f(x+tv) - f(x)|\ge t\cdot \epsilon/2$, and hence $f^{-1}$ is locally Lipschitz.
\end{proof}

\begin{proposition}[\cite{VeselyZajicek1989}]\label{prop:dc-inverse}
	If $f\colon U\to\R^n$ is a bi-Lipschitz embedding and is DC, then
	it is bi-DC.
\end{proposition}

Proposition \ref{prop:dc-inverse} is the \emph{DC-inverse function theorem} of Vesel{\'y} and Zaj{\'i}{\v c}ek \cite[Theorem~5.2]{VeselyZajicek1989}.
The rest of this subsection will review the proof of Proposition \ref{prop:dc-inverse}. The argument is relatively technical and will not be used elsewhere in this paper.

\begin{proof}[Proof of Proposition \ref{prop:dc-inverse}]
    Let $f^{(1)},\dots,f^{(n)}$ be the coordinate functions of $f$. After shrinking $U$, we may assume that $f$ is bounded on $U$ with uniformly bounded subdifferential, and that $f^{(i)} = g^{(i)} - h^{(i)}$, where $g^{(i)}$, $h^{(i)}$ are convex functions on $U$. Let $\alpha = \sum_i g^{(i)} + h^{(i)}$. Then the function $\alpha$ has the property that for each unit vector $v$, the function $\alpha+ \langle f,v\rangle $ is convex. Also assume that 
    \begin{equation}
    \label{eqn:inverse-lip-bound-f}
    |f(x)-f(y)|\ge \delta |x-y|.
    \end{equation}

    For $p,y\in \R^n$, define 
    \[
        \xi_p(x,y) = \alpha(x) - \langle p,x\rangle + |f(x) - y|.
    \]
    Then 
    \[
    \xi_p(x,y) = \sup_{v\in S^{n-1}} \alpha(x) - \langle p,x\rangle + \langle f(x)-y,v\rangle.
    \]
    The function 
    \[
    \alpha(x) - \langle p,x\rangle + \langle f(x)-y,v\rangle
    \]
    is the sum of a linear function in $y$ with a convex function in $x$, so it is convex on $U\times \R^n$. Therefore, $\xi_p$ is convex on $U\times \R^n$. Let 
    \[
    \tau_p (y) = \inf_{x\in U} \xi_p(x,y).
    \]
    Then $\tau_p$ is convex on $\R^n$. 

    Suppose $x_0\in U$ and $p_0\in \clarke \alpha(x_0)$, then $\alpha-\langle p_0, x\rangle$ achieves the minimum value at $x_0$. Let $y_0=f(x_0)$, then $\tau_{p_0}(y_0) = \xi_{p_0}(x_0,y_0)$. In fact, by the inverse Lipschitz bound \eqref{eqn:inverse-lip-bound-f}, we have 
    \[
    \xi_{p_0}(x,y_0)\ge \xi_{p_0}(x_0,y_0) + |f(x)- f(x_0)|\ge \xi_{p_0}(x_0,y_0) + \delta |x-x_0|.
    \]
    For each $p$ with $|p-p_0|<\delta$, we also have
    \[
    |(\xi_{p}(x,y_0) - \xi_{p}(x_0,y_0)) -   (\xi_{p_0}(x,y_0) - \xi_{p_0}(x_0,y_0))| = |\langle p-p_0,x-x_0\rangle | < \delta |x-x_0|.
    \]
    Combining the above two estimates yields $\xi_{p}(x,y_0) - \xi_{p}(x_0,y_0)>0$ for all $x$. So, for all $p$ with $|p-p_0|<\delta$, we have
    \[
    \tau_{p}(y_0) = \xi_p(x_0,y_0) = \alpha(x_0) - \langle p,x_0\rangle
    \]
    Hence for two choices $p,p'$ in the $\delta$-neighborhood of $p_0$, we have 
    \begin{equation}\label{eqn:tau_p_recover_x0}
    \tau_p(y_0) - \tau_{p'}(y_0) = \langle p'-p,x_0\rangle.
    \end{equation}

    Now fix $i\in \{1,\dots,n\}$.
    If we require that $p' = p + (\delta/2) e_i$ in \eqref{eqn:tau_p_recover_x0}, where $e_i$ is the $i$-th unit coordinate vector, then the $i$-th coordinate of $x_0$ equals 
    \[
    \frac{2}{\delta} \cdot (\tau_{p}(y_0) - \tau_{p'}(y_0)).
    \]
    Therefore, the $i$-th coordinate function of $f^{-1}$, when evaluated at $y_0$, is equal to 
    \[
    \frac{2}{\delta} \cdot (\tau_{p}- \tau_{p'}).
    \]
    
    By a standard compactness argument, there exist finitely many pairs $(p_1,p'_1),\dots,(p_N,p'_N)$, with $p_k' = p_k + (\delta/2) e_i$ for all $k$, such that for each $x \in U$, there exists $k$ with $p_k,p'_k$ both in the $\delta/2$-neighborhood of some element in $\clarke\alpha(x)$. Hence the $i$-th coordinate of $f^{-1}(y)$ is contained in the set 
    \[
    \left \{\frac{2}{\delta} \cdot (\tau_{p_1}(y)- \tau_{p_1'}(y)), \dots, \frac{2}{\delta} \cdot (\tau_{p_N}(y)- \tau_{p_N'}(y))\right\}
    \]
    for all $y\in f(U)$. Therefore, the desired result follows from the next \emph{DC selection lemma}.
\end{proof}

\begin{lemma}[DC selection lemma]
    Suppose $f_1,\dots,f_N$ is a finite collection of DC functions on the same domain $U$, and suppose $f:U\to \R$ is a continuous function that satisfies $f(x)\in \{f_1(x),\dots,f_N(x)\}$ for all $x\in U$. Then $f$ is a DC function. 
\end{lemma}

\begin{proof}
    After shrinking $U$, we may assume there is a function $\hat f$ such that $f_k+\hat f$ is convex on $U$ for all $k$. After replacing $f_k$ with $f_k+\hat f$, we may assume without loss of generality that all $f_k$'s are convex. Let 
    \[
        g = \sum_{1\le i\le j\le N} \max\{f_i,f_j\},
    \]
    we claimed that $h:= f+ g$ is convex.

    We only need to show that $h$ is locally convex. That is, for every $x\in U$, we need to show that there exists $\epsilon>0$, such that 
    \begin{equation}\label{eqn:convex-h-in-DC-selection}
    (1-t) h(x+ t v) + t h(x-(1-t) v) \ge h(x)
    \end{equation}
    for all $t\in [0,1]$ and $|v|\le \epsilon$. 
    Take $x_0\in U$. After reordering the functions, we may assume there exists an index $m$ such that $f_k(x_0) = f(x_0)$ if and only if $k\le m$. Since $f$ is continuous, we may take $\epsilon$ sufficiently small such that $f(x) \in \{f_1(x),\dots,f_m(x)\}$ for all $x$ with $|x-x_0|\le \epsilon$. Suppose $i,j\in \{1,\dots,m\}$ satisfy $f(x+ t v) = f_i(x+tv)$, and $f(x-(1-t) v) = f_j(x-(1-t) v)$. Let $h_{ij} = f + \max\{f_i,f_j\}$. Then 
    \[
    \begin{aligned}
    &(1-t) h_{ij}(x+ t v) + t h_{ij}(x-(1-t) v)\\
    = &  (1-t) (f_i(x+tv) + \max\{f_i(x+tv), f_j(x+tv)\}) \\
     & \qquad + t(f_j(x+(1-t)v) + \max\{f_i(x+(1-t)v), f_j(x+(1-t)v)\}) \\
     \ge & (1-t) (f_i(x+tv) + f_j(x+tv)) + t  (f_i(x+(1-t)v) + f_j(x+(1-t)v)) \\
     \ge & f_i(x) + f_j(x)  \\
     = & h_{ij}(x).
    \end{aligned}
    \]
    Since $h-h_{ij}$ is convex, this proves \eqref{eqn:convex-h-in-DC-selection}. So $h$ is locally convex, and hence it is convex. 
\end{proof}

\subsection{Minkowski estimates}\label{subsec:minkowski}

To establish generic transversality, we will need quantitative estimates on the Clarke differentials of DC functions. This subsection reviews a Minkowski estimate from \cite[Lemma 3.5]{FuPokornyRataj2017}. This estimate will be a key input in the proof of generic transversality in Section \ref{sec:transversality}. We review the proof of the Minkowski estimate here for the reader's convenience; the argument will not be used elsewhere in this paper.

\begin{proposition}[{\cite[Lemma 3.5]{FuPokornyRataj2017}}] 
\label{prop:minkowski-convex}
	Suppose $f\colon U\to\R$ is convex, where $U\subset\R^n$ is an
	open convex set. Then the set
	\[
		\{(x,p)\mid p\in\clarke f(x)-\clarke f(x)\}
	\]
	has locally finite $n$-dimensional Minkowski content.
\end{proposition}

\begin{proof}
    By Lemma \ref{lem:dc-operations}, adding a differentiable function to $f$ does not change $\clarke f - \clarke f$. By replacing $f$ with $f+|x|^2$, we may assume that $f$ has the following strict-convexity property: Suppose $s$ is a supporting linear function of $f$ at $x$, then for all $y\in U$, we have:
    \[
    f(y) - s(y) \ge |x-y|^2.
    \]
    After shrinking $U$, we also assume that $f$ is bounded and has uniformly bounded subdifferentials. 

    Choose a constant $r>0$. For $x,y\in U$ and $p\in \R^n$, define
    \[
        R_{x,p}(y) = f(y) - f(x) - \langle y-x,p\rangle + r^2.
    \]
    When $p\in \clarke f(x)$, the value of $R_{x,p}(y)-r^2$ measures the difference between $f$ and the supporting linear function at $x$ with slope $p$. For $p\in \clarke f(x)$, define 
    \[
        S_{x,p} = \{q\in \R^n\mid |\langle y-x, q\rangle |\le R_{x,p}(y)\text{ for all } y\}.
    \]

    The set $S_{x,p}$ has the following properties:

\claim{1} $B_0(2r)\subset S_{x,p}.$ Recall that the notation $B_x(r)$ denotes the closed ball with center $x$ and radius $r$.

    To prove Claim 1, note that since  $p\in \clarke f(x)$, the strict convexity property of $f$ implies 
    \[
    f(y)- f(x) - \langle y-x,p\rangle \ge |x-y|^2.
    \]
    Therefore, $R_{x,p}(y)\ge |x-y|^2 + r^2 \ge 2r |y-x|$. 

\claim{2} If $a,b\in \clarke f(x)$, then $a-b\in 2S_{x,(a+b)/2}$. 

To prove Claim 2, note that 
\[
f(y) \ge f(x) + \max\{ \langle y-x, a\rangle , \langle y-x, b\rangle\}.
\]
Therefore,
\[
\begin{aligned}
R_{x,(a+b)/2}(y)
&
\ge \max\{ \langle y-x, (a-b)/2\rangle , \langle y-x, (b-a)/2\rangle\} \\
& =  |\langle  y-x, (a-b)/2\rangle |.
\end{aligned}
\]

\claim{3} If $p\in \clarke f(x)$, $q\in \clarke f(y)$ satisfy $(p + \frac14 S_{x,p})\cap(q+\frac14 S_{x,q})\neq \emptyset$, then $S_{x,p}\subset 4S_{y,q}$ and $|x-y|\le \frac{\sqrt{6}}{3}r$. 

To prove Claim 3, suppose $\xi\in (p + \frac14 S_{x,p})\cap (q+\frac14 S_{x,q})$. Then 
\[
|\langle z-x, \xi-p\rangle| \le \frac14 R_{x,p}(z),
\quad
|\langle z-y, \xi-q\rangle| \le \frac14 R_{y,q}(z)
\]
for all $z\in U$. 

Note that $\langle z-x, \xi-p\rangle = R_{x,p}(z) -R_{x,\xi}(z)$. So we have
\begin{equation}\label{eqn:bound-R-xi-1}
\frac34 R_{x,p}(z)\le R_{x,\xi}(z) \le \frac54 R_{x,p}(z).
\end{equation}
Similarly,
\begin{equation}\label{eqn:bound-R-xi-2}
\frac34 R_{y,q}(z)\le R_{y,\xi}(z) \le \frac54 R_{y,q}(z).
\end{equation}
Let $u = R_{x,\xi}(z) - R_{y,\xi}(z)$. Then $u$ is independent of $z$. Plugging in $z=x$, we have
\[
u = R_{x,\xi}(x) - R_{y,\xi}(x) = r^2 - R_{y,\xi}(x) \le r^2 - \frac34 R_{y,q}(x) \le \frac14 r^2.
\]
Similarly, plugging in $u=y$ yields
\[
u = R_{x,\xi}(y) - R_{y,\xi}(y) =R_{x,\xi}(y) - r^2 \ge \frac34 R_{x,p}(y) - r^2 \ge -\frac14 r^2.
\]

By \eqref{eqn:bound-R-xi-1}, we have 
\[
\frac14 r^2 \ge u = R_{x,p}(y) - R_{y,q}(y) \ge \frac34 R_{x,p}(y) - r^2.
\]
Therefore 
\[
\frac34 R_{x,p}(y) \le \frac54 r^2.
\]
On the other hand, recall that we have $R_{x,p}(y)\ge |x-y|^2 + r^2$. Hence $|x-y|\le \frac{\sqrt{6}}{3}r$. 

We also have
\[
\begin{aligned}
& R_{x,p}(z)\le \frac43 R_{x,\xi}(z)\le \frac43 \left(R_{y,\xi}(z)+\frac14 r^2\right)\\
\le & \frac43 \left(\frac54 R_{y,q}(z)+\frac14 r^2\right) = \frac53 R_{y,q}(z) + \frac13 r^2 \le 2 R_{y,q}(z).
\end{aligned}
\]
Now suppose $v\in S_{x,p}$. Then 
\[
\begin{aligned}
|\langle z-y,v\rangle | &\le |\langle x-y,v\rangle| + |\langle z-x,v\rangle|\\
&\le R_{x,p}(y) + R_{x,p}(z) \,\le\, \frac{4}{3} R_{x,\xi}(y) + R_{x,p}(z)\\
&\le \frac{4}{3} (R_{y,\xi}(y) +\frac14 r^2)  + R_{x,p}(z) \,\le\, \frac{4}{3} (\frac{5}{4} R_{y,q}(y) +\frac14 r^2)  + R_{x,p}(z)\\
&= 2r^2 + R_{x,p}(z) \,\le\, 4 R_{y,q}(z). 
\end{aligned}
\]
Hence $v\in 4S_{y,q}$. This finishes the proof of Claim 3.

We can now prove the desired Minkowski estimate using the above claims. 
Recall that we have shrunk the domain of $f$ so that both $f$ and $\clarke f$ are uniformly bounded; we may further shrink the domain so that $S_{x,p}$ $(p\in \clarke f(x))$ are uniformly bounded. 
Let $(x_1,p_1),\dots,(x_N,p_N)$ be a maximal set such that $p_i\in \clarke f(x_i)$ and the sets $p_i+\frac14 S_{x_i,p_i}$ are disjoint in $\R^n$. Since $B(0,2r)\subset S_{x,p}$, such a maximal disjoint collection exists and has a uniformly bounded total volume. Claims 1-3 above then imply that the union of $B_{x_i}(2r)\times  5S_{x_i,p_i}\subset \R^n\times \R^n$ covers the $r$-neighborhood of the set
\[
A = \{(x,q)\mid q\in S_{x,p}, \text{ where }p\in \clarke f(x)\}.
\]
Since the total volume of $B_{x_i}(2r)\times  5S_{x_i,p_i}$ is bounded by $O(r^n)$, the set $A$ has a finite $n$-dimensional Minkowski content. By Claim 2, the set $A$ includes the set 
	\[
		\{(x,\frac12 p)\mid p\in\clarke f(x)-\clarke f(x)\}.
	\]
    So the set
    \[
		\{(x,p)\mid p\in\clarke f(x)-\clarke f(x)\}
	\]
	has a finite $n$-dimensional Minkowski content after shrinking the domain of $f$ to compact subsets.
\end{proof}

As a corollary, we have the following result, which is also implicitly established in \cite[Lemma 3.5]{FuPokornyRataj2017}.

\begin{corollary}\label{cor:minkowski-dc}
	Suppose $f,g\colon U\to\R$ are DC functions. Then the set
	\[
		\{(x,p)\mid p\in\clarke f(x)-\clarke g(x)\}
	\]
	has locally finite $n$-dimensional Minkowski content.
\end{corollary}

\begin{proof}
    After shrinking the domain, we may assume that $f=f_1-f_2$, $g=g_1-g_2$, where $f_1,f_2,g_1,g_2$ are convex functions. By Lemmas \ref{lem:dc-operations} and \ref{lem:max-sum-convex-clarke}, we have 
    \[
    \begin{aligned}
\clarke f - \clarke g & \subset \clarke f_1 - \clarke f_2 - \clarke g_1 + \clarke g_2 \\
& \subset (\clarke f_1 + \clarke g_2) - (\clarke f_2 + \clarke g_1) \\
& = \clarke (f_1 + g_2) - \clarke (f_2+g_1).
\end{aligned}
    \]  
    Hence, by replacing $(f,g)$ with $(f_1+g_2, f_2+g_1)$, we may assume without loss of generality that $f,g$ are both convex.

    Consider the function 
    \[
    \begin{aligned}
            F: U\times \R &\to \R\\
            (x,t) &\mapsto \max \{f+t,g\}.
    \end{aligned}
    \]
    At $t=g(x)-f(x)$, by Lemma \ref{lem:max-sum-convex-clarke}, we have
    \[
    \clarke F(x,t) = \Conv\{ \clarke f(x)\times \{1\}, \clarke g(x)\times \{0\}\}.
    \]
    For a fixed compact subset $K$ of $U$, let 
    \[
    \begin{aligned}
    A_K &= \{(x,p)\in K\times \R^n \mid p \in \clarke f(x) - \clarke g(x)\},\\
    B_K &= \{((x,t),(p,u))\in (K\times\R) \times (\R^n \times \R) \mid (p,u) \in \clarke F(x) - \clarke F(x)\}.
    \end{aligned}
    \]
    By Proposition \ref{prop:minkowski-convex}, we know that $B_K$ has a finite Minkowski content. There is a map
    \[
    \begin{aligned}
    \Phi: A_K\times [1/2,1]& \to B_K \\
    ((x,p),s) &\mapsto \left((x,g(x)-f(x)),(sp,s) \right),
    \end{aligned}
    \]
    which admits an inverse
    \[
    \Psi: ((x,t),(p,u)) \mapsto \left((x,p/u),u \right).
    \]
    The maps $\Psi$, $\Phi$ extend to bi-Lipschitz homeomorphisms between an open neighborhood of $A_K\times [1/2,1]$ and an open neighborhood of $\Phi(A_K\times [1/2,1])\subset B_K$. Hence the fact that $B_K$ has a finite $(n+1)$-dimensional Minkowski content implies that $A_K$ has a finite $n$-dimensional Minkowski content. 
\end{proof}

\section{Transversality}\label{sec:transversality}

This section develops the transversality theory for DC maps.

\begin{definition}\label{def:clarke-transverse}
	Suppose $f_1,\ldots,f_k$ are DC functions on $U\subset\R^n$.
	We say that $f_1,\ldots,f_k$ are \emph{Clarke transverse} at $x\in U$, if either $f_i(x)\neq 0$ for some $i$, or
	$f_1(x)=\dots=f_k(x)=0$, and there exist vectors $q_1,\dots,q_{n-k}\in \R^n$ such that 
    \[
    p_1,\dots,p_k,q_1,\dots,q_{n-k}
    \]
    are linearly independent for all choices of $p_i\in \clarke f_i(x)$.

    We say that $f_1,\ldots,f_k$ are \emph{Clarke transverse} on $U$, if they are Clarke transverse at every $x\in U$.
\end{definition}

\begin{remark}\label{rem:clarke-coordinates}
	Unlike the transversality condition in the smooth category, the Clarke transversality is not necessarily invariant under bi-DC changes of
	coordinates on $U$. For example, let $U=\R^2$ and $k=2$, let $f_1(x,y)=x$, $f_2(x,y)=y$. Let \[
\varphi(x,y)=\left(x+\max\{-y,0\},\,x+\max\{y,0\}\right).
\]
Then it is straightforward to verify that $\varphi$ is a bi-DC homeomorphism from $\R^2$ to $\R^2$, and $f_1\circ \varphi$, $f_2\circ \varphi$ are not Clarke transverse at the origin. 
\end{remark}

\begin{definition} Suppose $F:U\to \R^k$ is a DC map with coordinate functions $f_1,\dots,f_k$. Suppose $F(x) = (b_1,\dots,b_k)$. We say that $f$ is a \emph{Clarke submersion} at $x$, if $f_1-b_1,\dots,f_k-b_k$ are Clarke transverse at the common zero $x$. 
\end{definition}

\begin{remark}
Similar to the fact that Clarke transversality is not invariant under bi-DC coordinate changes, the 
  definition of Clarke submersion depends on the framing of $\R^k$. More precisely, if we compose $F$ with a linear automorphism of $\R^k$, then it may not preserve the Clarke submersion property. For example, let $U=\R^2$ and let $f_1(x,y)= x$, $f_2(x,y) = y+|x|$. Then it is straightforward to verify that $f_1,f_2$ are transverse at $(x,y)=(0,0)$, but $f_1+f_2, f_1-f_2$ are not transverse at $(x,y)=(0,0)$. 
\end{remark}

\begin{definition}\label{def:clarke-regular-value}
    We say that $b\in \R^k$ is a \emph{Clarke regular value} of a DC map $F:U\to \R^k$, if $F$ is a Clarke submersion at all points in $F^{-1}(b)$.
\end{definition}

It is convenient to introduce a topology on the space of DC functions.
\begin{definition}\label{def:topology-DC}
    Let $U$ be an open subset of $\R^n$. Define a topology on the set of all DC functions over $U$ as follows. For each DC function $f:U\to \R$, a compact subset $K\subset U$, and $\epsilon>0$, define 
    $\mathcal{U}_{K,\epsilon}(f)$ to be the set of DC functions $g:U\to \R$ such that for each $x\in K$ and $p\in \clarke g(x)$, there exists $x'\in U$, $p'\in \clarke f(x')$, such that $|x-x'|,|p-p'|<\epsilon$. The collection of all sets $\mathcal{U}_{K,\epsilon}(f)$ forms a sub-basis for a topology on the set of all DC functions over $U$. We denote this topological space as $\DC^{Cl}(U)$. 
\end{definition}

The next lemma shows that transversality is an open condition. 
\begin{lemma}\label{lem:clarke-transversality-open}
Suppose $f_1,\dots,f_k$ are Clarke transverse at $x\in U$. Then there exists an open neighborhood $V$ of $X$ and neighborhoods $W_1,\dots,W_k$ of $f_1,\dots,f_k$ in $\DC^{Cl}(U)$ respectively, such that for all choices of $g_i\in W_i$ and $y\in V$, the functions $g_1,\dots,g_k$ are Clarke transverse at $y$.
\end{lemma}

\begin{proof}
    The condition that $f_1,\dots,f_k$ are transverse at $x$ is equivalent to the existence of $q_1,\dots,q_{n-k}$ such that
    \begin{equation}\label{eqn:tranverse-ineq-condition}
    \sum_i |f_i(x)| + \inf_{p_1,\dots,p_k} |\det (p_1,\dots,p_k,q_1,\dots,q_{n-k})| > 0,
    \end{equation}
    where the infimum is taken for all $p_i\in \clarke f_i(x)$.
    By the semi-continuity property of the Clarke differential (Remark \ref{rmk:semi-continuity-clarke}), once $q_1,\dots, q_{n-k}$ are fixed, the inequality \eqref{eqn:tranverse-ineq-condition} is an open condition on $(x,f_1,\dots,f_k)$. 
\end{proof}

\begin{remark}
\label{rmk_clarke_submersion_open}
As a consequence of Lemma \ref{lem:clarke-transversality-open}, if $F:U\to \R^k$ is a DC map and is a Clarke submersion on $U$, and if $U'\Subset U$, then after a small perturbation in $\DC^{Cl}(U)$, the map $F$ is still a Clarke submersion on $U'$. 
\end{remark}

The next lemma shows that, at a transverse common zero of $f_1,\dots,f_n$, the functions can be viewed as coordinate functions after a local bi-DC homeomorphism.

\begin{lemma}\label{lem:transverses-implies-standard-coord}
Suppose $f_1,\dots,f_k$ are DC functions on $U$ that are Clarke transverse at a common zero $x$. Then there exists a small neighborhood $U_x$ of $x$ and linear functions $s_1,\dots,s_{n-q}$, such that 
\[
\begin{aligned}
F:U_x &\to \R^n\\
    y &\mapsto (f_1(y),\dots,f_k(y),s_1,\dots,s_{n-k})
\end{aligned}
\]
is a bi-DC embedding.
\end{lemma}

\begin{proof}
    Let $q_1,\dots,q_{n-k}$ be the vectors given by Definition \ref{def:clarke-transverse}, and let $s_1,\dots, s_{n-k}$ be linear functions with gradients $q_1,\dots,q_{n-k}$ respectively. Then by Propositions \ref{prop:clarke-inverse}, \ref{prop:dc-inverse}, we know that $F$ is locally a bi-DC embedding near $x$.
\end{proof}

In order for the concept of transversality to be useful, we need to show that it is a generic condition. This is given by the following proposition.

\begin{proposition}\label{prop:generic-clarke}
Suppose $f_1,\dots,f_k$ are DC functions on an open set $U\subset \R^n$. Consider $(a_1,b_1),\dots,(a_k,b_k)$, where $a_i\in \R^n$, $b_i\in \R$. Let $g_i(x) = f_i(x) + \langle  a_i,x\rangle + b_i$. Then the set of choices of $a_i,b_i$ such that $g_1,\dots,g_k$ are \emph{not} Clarke transverse on $U$ is contained in a countable union of compact subsets, each with finite codimension $1$ Minkowski content. 
\end{proposition}

\begin{remark}
As a consequence of Proposition \ref{prop:generic-clarke}, given DC functions $f_1,\dots,f_k:U\to \R$, they become Clarke transverse on $U$ after generic linear perturbations.
\end{remark}

\begin{proof}[Proof of Proposition \ref{prop:generic-clarke}]
    For each $x\in U$, let $W_x = \spann\sum_i(\clarke f_i - \clarke f_i)$, which is the linear space spanned by the compact convex set $\sum_i(\clarke f_i - \clarke f_i)$.  Then for $p_i\in \clarke f_i(x)$, the image of $p_i$ in $\R^n/W_x$ does not depend on the choice of $p_i$. Moreover, the space $W_x$ does not change under linear perturbations. 

    We say that $g_1,\dots,g_k$ are \emph{strongly transverse} at $x$, if either $x$ is not a common zero of all $g_i$'s, or $x$ is a common zero and the images of $\clarke g_1(x),\dots,\clarke g_k(x)$ are linearly independent in $\R^n/W_x$. Note that this condition holds if and only if there exists a linear map $\varphi: \R^n\to \R^k$ such that the images of $\clarke g_1(x),\dots,\clarke g_k(x)$ under $\varphi$ are all singletons and are linearly independent. Let $q_1,\dots,q_{n-k}$ be a basis of $\ker \varphi$, then $g_1,\dots,g_k$ are Clarke transverse with respect to $q_1,\dots,q_{n-k}$. Therefore, strong transversality implies Clarke transversality.

    We will prove a stronger result and show that the set of possible choices of $a_i,b_i$ such that $g_1,\dots,g_k$ are not \emph{strongly} transverse on $U$ is contained in a countable union of compact subsets, each with finite codimension-$1$ Minkowski content.  

    After shrinking $U$, assume $f_i=g_i-h_i$ where $g_i,h_i$ are convex. Let 
    \begin{equation}\label{eqn:defn-Q}
    Q=\sum_i (g_i+h_i).
    \end{equation}
    Then by Lemmas \ref{lem:dc-operations}, \ref{lem:max-sum-convex-clarke}, we have 
    \[
    \sum_i(\clarke f_i - \clarke f_i) \subset \sum_i \big((\clarke g_i - \clarke g_i) + (\clarke h_i - \clarke h_i)\big) = \clarke Q- \clarke Q.
    \]
    Since $\clarke Q- \clarke Q$ is a convex set that is symmetric with respect to the origin, we have
    \[
    \spann (\clarke Q- \clarke Q) = \bigcup_{m\in \N} m(\clarke Q - \clarke Q).
    \]
    Therefore, 
    \begin{equation}
    \label{eqn:W-x-covered-by-m}
            W_x\subset \bigcup_{m\in \N} m(\clarke Q(x) - \clarke Q(x)).
    \end{equation}

    We say that $g_1,\dots,g_k$ are non-transverse at $x$ \emph{with respect to the index $i$}, if $x$ is a common zero of $g_1,\dots,g_k$, and there exists coefficients $\lambda_1,\dots,\lambda_k\in \R$ with $\lambda_i= 1$ such that 
    \[
    \sum_i \lambda_i p_i \in W_x,
    \]
    where $p_i\in \clarke g_i(x)$. We only need to show that, for every $i$, the set of parameters such that $g_1,\dots,g_k$ are non-transverse with respect to the index $i$ is contained in a countable union of compact sets each with finite Minkowski content in codimension $1$. By symmetry, we only need to prove the statement for $i=1$.

    The parameters $a_1,\dots,a_k,b_1,\dots,b_k$ yield perturbed functions that are non-transverse at $x$ with respect to the index $1$ if and only if the following statement holds: let $p_i\in \clarke f_i(x)$; there exist $\lambda_2,\dots,\lambda_k$ such that
    \begin{equation}
        \label{eqn:non-transverse-condition}
             (p_1+ a_1) + \sum_{i=2}^k \lambda_i (p_i+a_i) \in W_x,\quad \text{ and }\quad
             b_i  = -f_i(x) - \langle a_i,x\rangle \text{ for all } i.
    \end{equation}
    Define 
    \[
    \begin{aligned}
        F:U\times \R^{k-1} &\to \R \\
        (x,\lambda_2,\dots,\lambda_k)&\mapsto f_1+\lambda_2f_2+\dots+\lambda_kf_k.
    \end{aligned}
    \]
    Locally, write $F=G-H$, where $G,H$ are convex. View the function $Q$ in \eqref{eqn:defn-Q} as a function on $U\times \R^{k-1}$ that does not depend on the $\R^{k-1}$-coordinate. Then by \eqref{eqn:W-x-covered-by-m}, if \eqref{eqn:non-transverse-condition} holds, then there exists $m\in \N$, such that 
    \begin{equation}\label{eqn:non-transverse-realized-in-graph}
    \begin{aligned}
            & \quad \left(-a_1 -\sum_{i\ge 2} \lambda_i a_i, f_2(x),\dots,f_k(x) \right)\\
            &  \in \clarke F (x,\lambda_2,\dots,\lambda_n)  + m \left(\clarke Q(x,\lambda_2,\dots,\lambda_n)- \clarke Q(x,\lambda_2,\dots,\lambda_n)\right)\\
            & \subset \clarke G - \clarke H + m(\clarke Q - \clarke Q) \\
            & = (\clarke G + m\clarke Q) - (\clarke H + m \clarke Q)\\
            & = \clarke (G + m Q) - \clarke (H + m  Q).
    \end{aligned}
    \end{equation}
    In the above calculation, starting from the third line, all Clarke differentials are evaluated at $(x,\lambda_2,\dots,\lambda_k)$. Let 
    \[
    \begin{aligned}
    &X_m = \{(x,\lambda_2,\dots,\lambda_k,p,u_2,\dots,u_k)\mid \\
    &\quad (p,u_2,\dots,u_k) \in \clarke (G + m Q) - \clarke (H + m Q) \text{ evaluated at } (x,\lambda_2,\dots,\lambda_k).\}
    \end{aligned}
    \]
    By Corollary \ref{cor:minkowski-dc}, the set $X_m$ has locally finite Minkowski content in dimension $n+k-1$. 
    
    By the inclusion relation \eqref{eqn:non-transverse-realized-in-graph}, every solution to \eqref{eqn:non-transverse-condition} can be obtained by the following procedure: (1) Take a point $(x,\lambda_2,\dots,\lambda_k,p,u_2,\dots,u_k)\in X_m$ for some $m\in \N$. (2) Choose $(a_2,\dots,a_k)\in (\R^n)^{k-1}$. (3) Define $a_1=-\sum_{i\ge 2} \lambda_i a_i - p$, and $b_i  = -f_i(x) - \langle a_i,x\rangle$. The above construction involves taking a point in $X_m\times (\R^n)^{k-1}$ and then computing the coefficients by Lipschitz maps. Therefore, the resulting set is covered by a countable collection of compact sets with finite Minkowski content in dimension 
    \[
    (n+k-1) + n(k-1) = nk+k-1,
    \]
    which is of codimension $1$ in the space of all choices of $a_i,b_i$. 
\end{proof}
\section{Fiber bundle over $I$}\label{sec:fiber-bundle}

The next proposition shows that bi-DC fiber bundles over $I$ are characterized by local properties. This result will be needed in Section \ref{sec:handle-smoothing-index-four}. 
\begin{proposition}\label{prop:fibers}
	Suppose $M$ is a compact bi-DC manifold with boundary. Suppose $h\colon M\to[0,1]$
	is a DC map such that, for every $x\in M$, there exist $\epsilon_x>0$ and a closed neighborhood
	$A_x$ of $x$ which is bi-DC homeomorphic to $\left([h(x)-\epsilon_x,h(x)+\epsilon_x]\cap[0,1]\right)
		\times N_x$ for some compact bi-DC manifold $N_x$ with boundary, where the map $h$  is identified with the projection onto the interval $[h(x)-\epsilon_x,h(x)+\epsilon_x]\cap[0,1]$.

	Then there exists a bi-DC manifold $N$ such that $M\cong [0,1]\times N$, where the map $h$ is given by the projection to the interval $[0,1]$. 
\end{proposition}

\begin{proof}
    By the assumptions, for each $t\in [0,1]$, the fiber $F_t := h^{-1}(t)$ is a compact bi-DC manifold, possibly with boundary.  To simplify notation, we use $I(t,\epsilon)$ to denote the interval $[t-\epsilon,t+\epsilon]\cap [0,1]$.

    We show that there exists $\delta>0$ such that for each $t\in [0,1]$, $t'\in I(t,\delta)$, there is a bi-DC homeomorphism $\varphi_{t,t'}: F_t\to F_{t'}$. Moreover, for a fixed $t$, we show that the map $\varphi_{t,t'}$ defines a bi-DC embedding from $F_t\times I(t,\delta)$ to $M$. This implies that all fibers $F_x$ are bi-DC homeomorphic to a fixed manifold $N$, and that $h^{-1}(J)\cong J\times N$ for every interval $J\subset[0,1]$ with length less than $2\delta$, where $h$ agrees with the projection to $J$. The proposition then follows by gluing the preimages $h^{-1}(J)$  together.

    Fix a metric on $M$.
    For each $x\in M$, we call the closed neighborhood $A_x$ in the assumption of the proposition a \emph{standard neighborhood} of $x$, and we call the images of $I(h(x),\epsilon_x)\times \pt\subset I(h(x),\epsilon_x)\times N_x$ in $A_x$ \emph{standard trajectories} in $A_x$.

    For $t\in [0,1]$, choose a partition of unity on $h^{-1}(t_0)$ of the form
    \[
        1 = \sum_{i=1}^N \sigma_i
    \]
   where each $\sigma_i$ is dominated by a standard neighborhood $A_i\cong I(h(x),\epsilon_i)\times N_i$. Let $\delta_1>0$ be a constant less than the minimum distance between $\supp \sigma_i$ and the boundary of $A_i$. Let $\delta_2>0$ be such that on each standard neighborhood $A_i\cong I(h(x),\epsilon_i)\times N_i$ above, for each $y\in N_i$, and each $t_1,t_2\in I(h(x),\epsilon_i)$ with $|t_1-t_2|\le \delta_2$, the distance between $(t_1,y)$ and $(t_2,y)$ with respect to the induced metric on $A_i$ is no greater than $\delta_1/(N+1)$. By compactness, we may choose the partition of unity such that $N$ has a uniform upper bound, and we may choose $\delta_1,\delta_2$ independent of $t$.

    For $t'\in I(t,\delta_2)$, we define a map from $F_t$ to $F_{t'}$ in $N$ steps. Let $\varphi_{t,t'}^{(0)}$ equal the identity on $F_t$. For each $k<N$, suppose we have a map $\varphi_{t,t'}^{(k)}:F_t\to M$ such that 
    \[
    h\circ \varphi_{t,t'}^{(k)} = t + (t'-t)\sum_{i=1}^k \sigma_i,\]
    and
    \[
    \dist (\varphi_{t,t'}^{(k)}(x), x)\le \frac{k\delta_1}{N+1},\quad \forall x\in F_t.
    \]
    Then the image $\varphi_{t,t'}^{(k)}(\supp \sigma_{k+1})$ is contained in $A_{k+1}$.
    We define $\varphi_{t,t'}^{(k+1)}$ by requiring that it is equal to $\varphi_{t,t'}^{(k)}$ on $F_t\setminus \supp \sigma_{k+1}$, and that on $\supp \sigma_{k+1}$, we move the image of $\supp \sigma_{k+1}$ from the image under $\varphi_{t,t'}^{(k)}$ along the standard trajectories in $A_i$ to increase the value of $h$ by $(t'-t)\sigma_{k+1}$.
    More precisely,
    let $\pi_i:A_i\to N_i$ be the projection, then the map $\varphi_{t,t'}^{(k+1)}$ is defined on $\supp \sigma_{k+1}$ so that it is the unique map that satisfies
    \[
    \begin{aligned}
    \pi_i\circ \varphi_{t,t'}^{(k+1)}(x) &= \pi_i\circ \varphi_{t,t'}^{(k)}(x)\\
    h\circ \varphi_{t,t'}^{(k+1)}(x) &= h\circ \varphi_{t,t'}^{(k)}(x) + (t'-t)\sigma_{k+1}(x),
    \end{aligned}
    \]
    for all $x\in \supp \sigma_{k+1}$. By the definition of $\delta_2$, we now have 
    \[
    \begin{aligned}
    h\circ \varphi_{t,t'}^{(k+1)} &= t + (t'-t)\sum_{i=1}^{k+1} \sigma_i,\\
    \dist (\varphi_{t,t'}^{(k+1)}(x), x)& \le \frac{(k+1)\delta_1}{N+1},\quad \forall x\in F_t.
    \end{aligned}
    \]
    Continuing this process, we get a map $\varphi_{t,t'}:=\varphi_{t,t'}^{N}: F_t\to F_{t'}$. A straightforward tracking of the construction shows that this map depends on $t'$ as a DC map. Also, applying the same construction gives a map $\varphi_{t',t}$, and the composition $\varphi_{t,t'}\circ \varphi_{t',t}$ is a map from $F_t$ to $F_t$ that preserves the boundary of the manifold, and when $\delta_2\to 0$, the composition is arbitrarily close to the identity in the Lipschitz norm. Therefore, by Proposition \ref{prop:dc-inverse}, the composition $\varphi_{t,t'}\circ \varphi_{t',t}$ is a bi-DC homeomorphism when $\delta_2$ is sufficiently small. The same statement also holds for $\varphi_{t',t}\circ \varphi_{t,t'}$. Therefore, the map $\varphi_{t,t'}$ is a bi-DC homeomorphism when $\delta_2$ is sufficiently small.

    This shows that $h^{-1}(I(t,\delta_2))$ is bi-DC homeomorphic to $I(t,\delta_2)\times F_t$, where $h$ agrees with the projection to the interval $I(t,\delta_2)$. Thus the proposition is proved. 
\end{proof}

Proposition \ref{prop:fibers} has the following corollary, which will be used in the proof of Proposition \ref{prop:4d-pl-ball} to control the topology of a subdivision after perturbations. 
\begin{corollary}\label{cor:intersections}
Let $U$ be an open subset of $\R^n$.
	Suppose $f_1,\dots,f_k:U\to \R$ are DC functions such that every nonempty subset of $\{f_1,\ldots,f_k\}$ is Clarke transverse. For each $i$, suppose $A_i$ is defined by
	$f_i\geq 0$, $f_i=0$, or $f_i\leq 0$. Suppose $\cap_i A_i$ is
	compact. Suppose $U'\Subset U$ satisfies $\cap_i A_i\subset U'$. Then there exist small neighborhoods $W_1,\dots,W_k$ of $f_1,\dots,f_k$ in the $\DC_{CL}$ topology so that the following holds. 
	Suppose $f'_i\in W_i$.  Let $A'_i\subset U'$ be defined analogously by
	$f_i'\geq 0$, $f_i'=0$, or $f_i'\leq 0$, according to $A_i$. Then
	$\cap_i A'_i$ is a compact bi-DC manifold possibly with boundary that is
	bi-DC homeomorphic to $\cap_i A_i$. 

    By further shrinking $W_1,\dots,W_k$, we may require that the bi-DC homeomorphism from $\cap_i A_i$ to $\cap_i A_i'$ be arbitrarily close to $\id$ in the $DC_{Cl}$ topology.  
\end{corollary}

\begin{proof}
For $t\in [0,1]$,  let $f_i(t)= tf_i +(1-t)f_i'$. 
View $f_1(t),\dots,f_k(t)$ as functions on $U\times [0,1]$. When the perturbations are small in the $\DC_{Cl}$ topology, the $\R$ coordinates of the Clarke differential of $f_i(t)$ are arbitrarily small, and the $\R^n$ coordinates are included in an arbitrarily small neighborhood of the Clarke differential of $f_i$. Therefore, when the perturbation is sufficiently small, every subset of $\{f_1(t),\dots,f_k(t)\}$ is Clarke transverse as functions on $U\times [0,1]$. 

Let $A_i(t)\subset U$ be defined by
	$f_i(t)\geq 0$, $f_i(t)=0$, or $f_i(t)\leq 0$ according to $A_i$. Let $\widetilde{A}_i=\cup_{t\in[0,1]} A_i(t)\times \{t\}\subset U\times [0,1]$. Then by Lemma \ref{lem:transverses-implies-standard-coord}, the intersection $\cap_i\widetilde{A}_i$ is a bi-DC manifold with boundary, and the projection to $[0,1]$ satisfies the conditions of Proposition \ref{prop:fibers}. So the desired result follows.
\end{proof}

\section{Proof of handle regularization when the index $\neq 4$}
\label{sec:handle-smoothing-other-indices}

In this section, we prove the handle regularization theorem (Theorem \ref{thm:handle-smoothing}) when the index of the handle is not $4$.

Before starting the proof, note that if $f,g:B^n\to \R^n$ are two embeddings such that $f=g$ near the boundary, then $\Ima(f) = \Ima(g)$.
\begin{proof}[Proof of Theorem \ref{thm:handle-smoothing} when $k\neq 4$]

Suppose $k\neq 4$.
Let $f:B^i\times B^k\to \R^{i+k}$ be a bi-DC embedding that is PL near $B^i\times \partial B^k$. We need to construct a bi-DC embedding $g:B^i\times B^k\to \R^{i+k}$ that is equal to $f$ near $\partial(B^i \times B^k)$ and is PL near the core of the handle $\{0\}\times B^k$.

\step{1} First, observe that the condition $g=f$ near $\partial(B^i \times B^k)$ can be relaxed to the property that $\Ima(g) = \Ima(f)$ and $g$ is PL near $\partial (B^i\times B^k)$. 

In fact, assume there exists $g_0:B^i\times B^k\to \R^{i+k}$ such that $\Ima(g_0) =\Ima(f)$, and $g_0$ is PL near $\partial (B^i\times B^k)$ and $\{0\}\times B^k$. Then there exists a PL homeomorphism $h:B^i\times B^k \to B^i\times B^k$ that equals $g_0^{-1}\circ f$ near $\partial(B^i\times B^k)$. Letting $g=g_0\circ h$ then yields a map $g$ that equals $f$ near $\partial (B^i\times B^k)$ and is PL near the core of the $k$-handle. 

We say that a bi-DC embedding $g:B^i\times B^k\to \R^{i+k}$ is \emph{equivalent} to $f$, if $\Ima(g) = \Ima(f)$ and $g$ is PL near $\partial (B^i\times B^k)$. It is clear that this equivalence relation is transitive. 
We will construct the desired map by modifying $f$ in its equivalence class in several steps, and the final step will produce a map that is PL near the core of the handle. 

In the following, we denote $\Ima(f)$ by $H$. We will construct the desired maps by working with the inverse map $f^{-1}:H\to B^i\times B^k$. Let $\varphi_1:H\to \R^i$ be the composition $\pi_1\circ f^{-1}$, and let $\varphi_2:H\to \R^k$ be the composition $\pi_2\circ f^{-1}$,
where 
\[
\pi_1:B^i\times B^k\to B^i,\quad \pi_2:B^i\times B^k\to B^k
\]
are the projections.

\step{2}  
In this step, we show that we may modify $f$ in its equivalence class so that $\varphi_1$ is a Clarke submersion near $\varphi_1^{-1}(0)$. In fact, we will achieve this without modifying $\varphi_2$. 

By Proposition \ref{prop:generic-clarke}, after a generic linear perturbation of $\varphi_1$, the point $0\in B^i$ is a Clarke regular value (see Definition \ref{def:clarke-regular-value}). After a PL cutoff, we may assume that $\varphi_1$ is perturbed to a map $\varphi_1'$ that is only different from $\varphi_1$ in an arbitrarily small neighborhood of $\varphi^{-1}(0)$ and that $\varphi_1'-\varphi_1$ has an arbitrarily small Lipschitz norm. By the DC inverse function theorem (Proposition \ref{prop:dc-inverse}), the perturbed map
\[
\psi: (\varphi_1',\varphi_2):H\to B^i\times B^k
\]
is still a bi-DC embedding, and the image of $\varphi_1'$ on each fiber of $\varphi_2:H\to \R^k$ is the same as the corresponding image of $\varphi_1$, so $\psi(H) = B^i\times B^k$. Since $\varphi_1'$ is obtained from $\varphi_1$ by linear perturbations and PL cutoffs, we know that $\psi^{-1}:B^i\times B^k\to H$ is equivalent to $f$.

Let $f' = \psi^{-1}$. Then $0$ is a Clarke regular value of $\pi_1\circ (f' )^{-1}:H\to \R^i$. To simplify notation, in the following, we will replace $f$ by $f'$ and assume without loss of generality that $0$ is a regular value of $\varphi_1$.

\step{3} In this step, we further modify $f$ in its equivalence class so that $\varphi_1$ is a PL Clarke submersion near $\varphi_1^{-1}(0)$. To achieve this, we need to modify both $\varphi_1$ and $\varphi_2$. 

We will perturb $f^{-1} = (\varphi_1,\varphi_2)$ locally. For a point $x$ on the boundary of $\varphi_1^{-1}(0)$, the map $\varphi_1$ is already PL near $x$, so there is nothing to do. For a point $x$ in the interior of $\varphi_1^{-1}(0)$, since $\varphi_1$ is a Clarke submersion near $x$, by Lemma \ref{lem:transverses-implies-standard-coord}, there exists a linear map $\tau_x:\R^{i+k}\to \R^k$ and neighborhoods $V_x\Subset U_x$ of $x$ such that 
\[
\xi: (\varphi_1,\tau_x): U_x\to \R^{i+k}
\]
is a bi-DC embedding where the eigenvalues of the generalized Jacobian are bounded away from zero. We will perturb the map $h$ on $U_x$. Apply smooth mollification to $\varphi_1$ and use a cutoff function to obtain
\[
\xi': (\varphi_1',\tau_x): U_x\to \R^{i+k}
\]
such that $\Ima(\xi') = \Ima(\xi)$, and $\xi'=\xi$ near $\partial U_x$, and $\varphi_1'$ is smooth near $\varphi_1'^{-1}(0)\cap V_x$. 
Note that the mollification can be made arbitrarily close to the original map in the $\DC_{Cl}$ topology, so the condition that the eigenvalues of the generalized Jacobian are bounded away from zero is preserved on compact subsets. Hence we may require that $\xi'$ is a bi-DC embedding and that $\varphi_1'$ is a smooth submersion near $\varphi_1'^{-1}(0)\cap V_x$.
Applying a PL approximation to the smooth part of $\varphi_1'$ then yields an embedding 
\[
\xi'': (\varphi_1'',\tau_x): U_x\to \R^{i+k}
\]
such that $\Ima(\xi'') = \Ima(\xi)$, and $\xi''=\xi$ near $\partial U_x$, and $\varphi_1''$ is a PL Clarke submersion near $\varphi_1''^{-1}(0)\cap V_x$. 
We replace $\res{h}{U_x}$ with $h\circ \xi^{-1}\circ \xi''$. Then, after the change, the map $\varphi_1$ becomes $\varphi_1''$ on $U_x$. 
The perturbations can be made to preserve the existing PL regions (after an arbitrarily small shrinking of the PL region), so a standard argument shows that we can apply the local perturbations finitely many times so that $\varphi_1$ becomes a PL Clarke submersion near $\varphi_1^{-1}(0)$. 

As before, we replace $f$ with the perturbed $f$ and assume that $\varphi_1$ is a PL Clarke submersion near $\varphi_1^{-1}(0)$ in the following discussions. 

\step{4} Let $V\subset B^i$ be a closed PL ball containing $0$ in the interior such that $\varphi_1$ is a PL Clarke submersion on $\varphi_1^{-1}(V)$. Then $\varphi_1^{-1}(0)$ is a PL submanifold of $H$, and there is a PL isomorphism
\[
\Phi:V\times \varphi_1^{-1}(0)\to \varphi_1^{-1}(V)
\]
such that the map
\[
\Phi\circ \res{f}{V\times B^k}: V\times B^k \to V\times \varphi_1^{-1}(0)
\]
is a bi-DC homeomorphism that is PL near $V\times \partial B^k$ and preserves the $V$-coordinates. If $k\neq 4$, by the PL Poincar\'e theorem in dimension $k$, we know that $\varphi_1^{-1}(0)$ must be PL homeomorphic to $B^k$. By the Alexander trick, there exists $g:V\times B^k \to V\times \varphi_1^{-1}(0)$ that preserves the $V$-coordinates, equals $\Phi\circ f$ near $\partial(V\times  B^k)$, and is PL near $\{0\}\times B^k$. Replacing $\res{f}{V\times B^k}$ by $\Phi^{-1}\circ g$ then yields a bi-DC homeomorphism $B^i\times B^k\to H$ that is equivalent to the original $f$ and is PL near $\{0\}\times B^k$
\end{proof}

\begin{remark}\label{rmk:miss-result-for-4-handle}
    In the proof above, the only place we need $k\neq 4$ is in the final step, where we need the fact that if $M$ is a PL manifold homeomorphic to $B^k$ and $\partial M$ is PL homeomorphic to $S^{k-1}$, then $M$ must be PL homeomorphic to $B^k$. In the next section, we will show that for $k=4$, if we further assume that $M$ is bi-DC homeomorphic to the standard $B^4$ and that the bi-DC homeomorphism is PL near the boundary, then $M$ must be PL homeomorphic to $B^4$. This allows us to apply the same argument for $k=4$.
\end{remark}
\section{Proof of handle regularization when the index $=4$}
\label{sec:handle-smoothing-index-four}

Let $I=[0,1]$.
The main result of this section is the following proposition, which will finish the proof of the handle regularization theorem when $k=4$ by Remark \ref{rmk:miss-result-for-4-handle}.

\begin{proposition}\label{prop:general-ball-emb}
    Suppose $f: I^4\to M$ is a bi-DC embedding from $I^4$ to a 4-dimensional PL manifold $M$ such that $f$ is PL near $\partial I^4$. Then $\Ima(f)$, with the induced PL structure from $M$, is PL homeomorphic to $I^4$.
\end{proposition}

In fact,  Proposition \ref{prop:general-ball-emb} will follow from its special case when $M=\R^4$:
\begin{proposition}
\label{prop:4d-pl-ball}
    Suppose $f:I^4\to \R^4$ is a bi-DC embedding that is PL near $\partial I^4$, then $\Ima(f)$, with the induced PL structure from $\R^4$, is PL homeomorphic to $I^4$. 
\end{proposition}

\begin{proof}[Proof of Proposition \ref{prop:general-ball-emb} assuming Proposition \ref{prop:4d-pl-ball}]
    Suppose $f: I^4\to M$ is a bi-DC embedding from $I^4$ to a 4-dimensional PL manifold $M$ such that $f$ is PL near $\partial I^4$. Take a PL handle decomposition of $I^4$ so that the image of every handle is contained in a local chart. The result of Section \ref{sec:handle-smoothing-other-indices} allows us to modify $f$ to PL embeddings on all the handles with indices $<4$. Since every $4$-handle is contained in a local chart, Proposition \ref{prop:4d-pl-ball} then shows that the image of every $4$-handle is a PL ball, so we can make a further modification at the $4$-handles to make $f$ a PL embedding. The operations preserve $f$ near $\partial I^4$, so the image of $f$ does not change.  Therefore, $\Ima(f)$ is PL homeomorphic to the standard $I^4$.
\end{proof}

The rest of the section is devoted to the proof of Proposition \ref{prop:4d-pl-ball}. The general idea is that, since every bi-DC homeomorphism has a tangent cone at every given point, it tends to map small star-shaped sets to star-shaped sets. We can make this observation quantitative and decompose the bi-DC homeomorphism $f$ into a union of maps between small star-shaped sets. Note that every star-shaped subset of $\R^4$ whose boundary is PL and transverse to radial rays must be PL homeomorphic to $B^4$. We can then control the PL topology of $\Ima(f)$ by gluing the small star-shaped PL balls in the image.

\subsection{Quantitative estimates for star-shaped domains}
We start by introducing some terminology that allows us to control the star-shaped property quantitatively.

We will use $D_vf(x)$ to denote the directional derivative of $f$ at $x$ in the direction $v$, and use $B_x(r)$ to denote the closed ball with center $x$ and radius $r$. 

\begin{definition}
For $v\in \R^n\setminus\{0\}$, $\theta\in (0,\pi/2)$, define $C(v,\theta)$ to be the set of all $v'\in S^{n-1}$ such that the angle between $v$ and $v'$ is no greater than $\theta$.
\end{definition}

\begin{definition}\label{def:star-shape}
We say that a closed set $P\subset \R^n$ is a star-shaped domain with center $x_0$, if $x_0$ is in the interior of $P$, and for every unit vector $v$, we have $\{t\in [0,+\infty)\mid x_0+tv\in P\}$ is of the form $[0,r]$ for some $r>0$. 
\end{definition}

\begin{remark}
By the convention in Definition \ref{def:star-shape}, every star-shaped domain is bounded. In fact, consider the function $\varphi: S^{n-1}\to (0,+\infty)$ that takes $v\in S^{n-1}$ to the maximum value of $r$ such that $x_0+rv\in P$. Since we assume $P$ is closed, the function $\varphi$ is upper semi-continuous, so it has a finite upper bound.
\end{remark}

\begin{definition}\label{def:theta-star-shape}
    Suppose $g$ is a bi-DC function on an open set $U\subset \R^n$ such that $\{x\mid g(x)\ge 0\}$ is a star-shaped domain with center $x_0$, and $g(x_0)>0$. 
    Suppose $\theta\in (0,\pi/2)$. We say that $g$ defines a \emph{$\theta$-star-shaped} domain $\{x\mid g(x)\ge 0\}$ with center $x_0$, if for every $x\in g^{-1}(0)$, there exists an open neighborhood $V_x$ of $x$ and a constant $\tau_x> 0$ such that 
    \[
    D_{v} g(y)\le -\tau_x
    \]
    for every $v\in C(x-x_0, \theta)$ and $y\in V_x$. 
\end{definition}

Note that the $\theta$-star-shape property depends not only on the domain but also on the defining function $g$. 

\begin{remark}\label{rmk:theta-star-shape-Lip-open}
Since directional derivatives are bounded by Lipschitz norms, given $x_0$ and $\theta$, the set of DC functions $g$ that define a $\theta$-star-shaped domain with center $x_0$ is open under the Lipschitz norm. 
\end{remark}

\begin{lemma}\label{lem:small-fluctuation-gamma-preserve-ray-property}
Suppose $\theta\in (0,\pi/2)$ and $g$ defines a closed $\theta$-star-shaped domain with center $x_0$. Let $\theta'\in (0,\theta)$.
Then there exists $\delta>0$ depending on $\theta,\theta'$ such that the following holds. 
Suppose $\gamma:[0,R]\to \R^n$ is a bi-DC locally flat embedding such that $\gamma(0)=x_0$ and 
\begin{equation}\label{eqn:angle-between-gamma-ti}
\left|\frac{\dot\gamma(t_1)}{|\dot\gamma(t_1)|} - \frac{\dot\gamma(t_2)}{|\dot\gamma(t_2)|}\right|<\delta
\end{equation}
for all $t_1,t_2\in [0,R]$. Then 
\begin{enumerate}
    \item There is at most one $t$ with $g(\gamma(t))=0$.
    \item If $\gamma(t)=0$, then there exists a neighborhood $V$ of $\gamma(t)$ and a constant $\tau>0$ such that
    \[
        D_{v} g(y)\le -\tau
    \]
    for every $v\in C(\dot\gamma(t), \theta')$ and $y\in V$. 
\end{enumerate}
\end{lemma}

Here, $\dot\gamma(t)$ denotes the directional derivative 
\[
   \dot\gamma(t):=  \lim_{u\to 0+} \frac{\gamma(t+u)-\gamma(t)}{u}.
\]
Since $\gamma$ is assumed to be a bi-DC locally flat embedding, the derivative $\dot\gamma(t)$ exists everywhere and is nonzero. 

\begin{proof}[Proof of Lemma \ref{lem:small-fluctuation-gamma-preserve-ray-property}]

    We take $\delta = 2\sin ((\theta-\theta')/4)$. Then by \eqref{eqn:angle-between-gamma-ti}, for each $t_1,t_2\in [0,R]$, the angle between $\dot\gamma(t_1)$ and $\dot\gamma(t_2)$ is no greater than $(\theta-\theta')/2$. Therefore, $\gamma$ is injective, and for $t>0$, the angle between $\overrightarrow{\gamma(0)\gamma(t)}$ and $\dot\gamma(t)$ is no greater than $(\theta-\theta')/2$. By the $\theta$-star-shape assumption, if $\gamma(t)=0$, then $D_{\dot\gamma(t')}g(t')<0$ when $t'$ is sufficiently close to $t$. This shows that there is at most one $t$ with $\gamma(g(t))=0$.
    
    By Definition \ref{def:theta-star-shape}, there exists a neighborhood $V$ of $\gamma(t)$ and a constant $\tau>0$ such that 
    \[
    D_{v} g(y)\le -\tau
    \]
    for every $v\in C(\overrightarrow{\gamma(0)\gamma(t)}, \theta)$ and $y\in V$. Since the angle between $\dot\gamma(t)$ and $\overrightarrow{\gamma(0)\gamma(t)}$ is no greeter than $(\theta-\theta')/2$, we have 
    \[
    C(\dot\gamma(t), \theta')\subset C(\overrightarrow{\gamma(0)\gamma(t)}, \theta),\]
    so Statement (2) is proved.
\end{proof}

The next lemma shows that for a bi-DC homeomorphism, the directional derivatives on the rays starting from a base point converge uniformly as they approach the base point.   

\begin{lemma}\label{lem:uniform-convergence-directional-derivative}
    Suppose $g:U\to \R$ is a DC function, where $U\subset \R^n$ is an open set. Fix $x\in U$. Then for each $\epsilon>0$, there exists $\delta>0$, such that for each unit vector $v$ and each $t\in [0,\delta]$, we have 
    \[
        |D_vg(x+tv) - D_v g(x)|<\epsilon.
    \]
\end{lemma}
\begin{proof}
Without loss of generality, we may assume that $g$ is convex.
Take $r>0$ such that $g$ is Lipschitz on $B_x(r)$. Let $C>0$ be a Lipschitz constant.

For $t\in [0,r]$, define 
\[
h_t(v) = \frac{g(x+tv) - g(x)}{t}.
\]
Then for every fixed $t$, the function $h_t(v)$ is $C$-Lipschitz with respect to $v\in S^{n-1}$. Since $\lim_{t\to 0+} h_t(v)$ converges to $D_vg(x)$ pointwise as functions on $v\in S^{n-1}$, the convergence is uniform. By convexity, we have 
\[
\begin{aligned}
D_vg(x)
&\le D_vg(x+tv)\,\le\, \frac{g(x+2tv)-g(x+tv)}{t}\\
&=2h_{2t}(v)-h_t(v)\,\le\, 2h_{2t}(v)-D_vg(x).
\end{aligned}
\]
Therefore, the uniform convergence of $\lim_{t\to 0+} h_t(v)$ implies the desired result.
\end{proof}

Combining the lemmas above yields the following result.

\begin{lemma}\label{lem:star-shape-estimate-under-f}
    Suppose $f:U\to \R^n$ is a bi-DC embedding, where $U$ is an open subset of $\R^n$. Then for each $x_0\in U$ and $\theta\in (0,\pi/2)$, there exists $\epsilon>0$ and $\omega>0$ such that if $g$ defines a $\theta$-star-shaped domain centered at $x_0$ and contained $B_{x_0}(\epsilon)$, then  $g\circ f^{-1}$ defines a $\omega$-star-shaped domain in $\Ima(f)$ with center $f(x_0)$.

    Moreover, the constant $\omega$ only depends on $\theta$ and the bi-Lipschitz constant of $f$ near $x_0$.
\end{lemma}

\begin{proof}
Choose a fixed $\theta'\in (0,\theta)$, and let $\delta$ be given by Lemma \ref{lem:small-fluctuation-gamma-preserve-ray-property} with respect to $\theta$, $\theta'$. By Lemma \ref{lem:uniform-convergence-directional-derivative}, there exists $\delta_1>0$ depending on $x$ such that for each straight ray with arc-length parameterization $\eta:[0,r]\to f(U)$ such that $\gamma(0)=f(x_0)$ and $r\le \delta_1$, the curve $\gamma = f^{-1}\circ \eta:[0,r]\to U$ has the property that  
\[
\left|\frac{\dot\gamma(t_1)}{|\dot\gamma(t_1)|} - \frac{\dot\gamma(t_2)}{|\dot\gamma(t_2)|}\right|<\delta
\]
for all $t_1,t_2\in [0,r]$. By Lemma \ref{lem:small-fluctuation-gamma-preserve-ray-property}, if $\gamma(t)$ is on the zero locus of $g$, where $g$ defines a $\theta$-star-shaped domain with center $x$,  then there exists a neighborhood $V$ of $\gamma(t)$ where the directional derivatives of $g$ in all $v\in C(\dot\gamma(t),\theta')$ have a uniform negative upper bound. 

Since $f$ is a bi-DC embedding, it has a tangent cone. Moreover, since $f$ is locally bi-Lipschitz, the tangent cone is also bi-Lipschitz. Let $Tf:\R^n\to\R^n$ be the tangent cone of $f$ at $\gamma(t)$ and let $L\ge 1$ be a bi-Lipschitz constant of $Tf$. For $v, v'\in S^{n-1}$, let $\angle(v,v')$ denote their angle. Then the bi-Lipschitz property of $Tf$ implies
\[
\frac{1}{L^2} \sin \frac{\angle(Tf(v),Tf(v'))}{2}\le \sin \frac{\angle(v,v')}{2} \le L^2 \sin \frac{\angle(Tf(v),Tf(v'))}{2}.
\]
As a consequence, on the open set $f(V)$, the directional derivatives of $g\circ f^{-1}$ in all $v\in C(\dot\eta(t),\omega)$ has a uniform negative upper bound, if we take
\[
\omega = 2 \arcsin \left(\frac{\sin (\theta'/2)}{L^2}\right).
\]
So the desired result is proved. 
\end{proof}

\subsection{A covering argument}
Now we establish a covering argument that will allow us to decompose the cube into small star-shaped domains such that Lemma \ref{lem:star-shape-estimate-under-f} is applicable.

For $d\in (0,1)$, let $I_d=[(1-d)/2, (1+d)/2]$ denote the interval with length $d$ and center $1/2$. Then $I_d^n$ is the cube in $I^n$ with the same center and edge length $d$.  Let $\mathring{I}^n$, $\mathring{I}_d^n$,  $\mathring{B}_x(r)$ denote the interiors of $I^n$, $I_d^n$, $B_x(r)$ respectively.
\begin{lemma}\label{lem:covering-argument}
   Suppose every $x\in\mathring{I}^n$ is assigned a positive radius $r_x>0$. Let $d\in (0,1)$. Then there exist finitely many balls with centers $x_1,\dots,x_m \in I_{d}^n$ and radii $\rho_1,\dots,\rho_m$ such that 
   \begin{enumerate}
       \item $\rho_i\le r_{x_i}$ for all $i$,
       \item ${B}_{x_i}(\rho_i)$ cover an open neighborhood of $I_d^n$,
       \item $x_i$ is not contained in $\mathring{B}_{x_j}(\rho_j)$ whenever $j\neq i$.
   \end{enumerate} 
\end{lemma}

Statement (3) above is equivalent to the inequality $|x_i-x_j|\ge \max\{\rho_i,\rho_j\}$ for all $i\neq j$.

\begin{proof}
For each $x$, let $\rho_x\le r_x$ be the maximum possible value such that $\rho_x = 2^{-k}$, $k\in \N$. We construct the desired covering inductively as follows. We show that for each $k$, there exist finitely many balls $B(x_i,\rho_{x_i})$ with $\rho_{x_i} \ge 2^{-k}$, such that:
\begin{enumerate}
    \item $x_i\in I_{d}^n$.
    \item  $x_i$ is not contained in $\mathring{B}(x_j,\rho_{x_j})$ for all $i\neq j$. 
    \item Every $x\in I_{d}^n$ with $\rho_x \ge 2^{-k}$ is contained in some $\mathring{B}(x_i,\rho_{x_i})$.
\end{enumerate}
The statement is clear for $k=0$. Suppose $\{B(x_i,\rho_{x_i})\}$ is a collection of balls that satisfy the desired condition for $k=m$.  For $k=m+1$, take a maximal collection of balls $B_{y_i}(\rho_{y_i})$ such that $y_i\in I_{d}^n$, and $\rho_{y_i}=2^{-m-1}$, and that each $y_i$ is not covered by any $\mathring{B}_{y_j}(\rho_{y_j})$ with $j\neq i$ or any $\mathring{B}_{x_j}(\rho_{x_j})$. Such a maximal collection exists because we have $|y_i-y_j|\ge 2^{-m-1}$, which implies an upper bound on the possible number of $y_i$'s. If $\{B(y_i,\rho_{y_i})\}$ is a maximal family as above, then the union of  $\{\mathring{B}(x_i,\rho_{x_i})\}$ and $\{\mathring{B}(y_i,\rho_{y_i})\}$ covers all points $x\in  I_{d}^n$ with $\rho_x\ge 2^{-m-1}$. Therefore, the induction step is proved.

Letting $k\to \infty$ above yields a countable cover of $I_d^n$ by open balls that satisfies Statements (1)-(3) of the lemma.
By the compactness of $I_d^n$, we may take a finite subcover. Hence the desired result is proved. 
\end{proof}

Using Lemma \ref{lem:covering-argument}, we obtain the following lemma:

\begin{lemma}\label{lem:tessellation}
Suppose $f:I^n\to \R^n$ is an embedding that is PL near the boundary. 
For each $d\in(0,1)$, 
    there exist finitely many DC functions $g_1,\dots,g_k$ and points $x_1,\dots,x_k\in I_d^n$, and $\omega\in (0,\pi/2)$, such that 
    \begin{enumerate}
        \item The zero loci of all $g_i-g_j$ $(0\le i<j\le k)$ and $g_i$ $(1\le i\le k)$ are smoothly transverse (that is, each function is smooth near the zero locus and is transverse to $0$), and every sub-collection of the zero loci intersects transversely.
        \item For each $i=1,\dots,k$, the function
    \[
        h_i := \min\{g_i,\min_{j\neq i} (g_i-g_j)\}
    \]
    defines a $(\pi/4)$-star-shaped domain $P_i$ with center $x_i$. 
    \item Each $P_i$ ($i=1,\dots,k$) is contained in a ball $\mathring{B}_{x_i}(2\rho_i)$, where the radius $\rho_i$ satisfies the following property: If $h$ is a DC function on $\mathring{B}_{x_i}(2\rho_i)$ that defines a  $(\pi/4)$-star-shaped domain  with center $x_i$, then $h\circ f^{-1}$ defines a $\omega$-star-shaped domain in $\Ima(f)$ with center $f(x_i)$.
    \item The union of $P_i$ $(i\ge 1)$ covers a neighborhood of $I_d$. 
    \end{enumerate}
\end{lemma}

\begin{remark}
    The constant $\pi/4$ above can be changed to any positive constant less than $\pi/3$. We use an explicit constant to simplify the notation.
\end{remark}

\begin{remark}
    Let $P_0 = \overline{I_d^n\setminus \cup_{i\ge 1} P_i}$. Then the $P_i$'s ($i\ge 0$) are smooth manifolds with corners that cover $I^n$. The intersection of every subset of $\{P_0,\dots,P_k\}$ is also a smooth manifold with corners.
\end{remark}

\begin{proof}
By Lemma \ref{lem:star-shape-estimate-under-f}, there exists a constant $\omega\in (0,\pi/2)$ depending on $f$ such that for each $x\in \mathring{I}^n$, there exists $r_x>0$ such that for every DC function $h$ that defines a $(\pi/4)$-star-shaped domain in $\mathring{B}_x(2r_x)$, the composition $h\circ f^{-1}$ defines a $\omega$-star-shaped domain in $f(\mathring{B}_x(2r_x))$. 

Let $x_1,\dots,x_m \in I_{d}^n$ and radii $\rho_1,\dots,\rho_m$ be given by Lemma \ref{lem:covering-argument} with respect to the radius function $r_x$ above. That is, we have $\rho_i\le r_{x_i}$ for each $i$, and ${B}_{x_i}(\rho_i)$ cover a neighborhood of $I_d^n$, and $x_i\notin \mathring{B}_{x_j}(\rho_j)$ for each pair $i\neq j$. 

We claim that the functions $g_i(x) = \rho_i-|x-x_i|$ satisfy Statements (2)-(4). We can then take a generic perturbation of the centers $x_i$ and radii $\rho_i$ to achieve (1). By Remark~\ref{rmk:theta-star-shape-Lip-open}, a sufficiently small smooth perturbation preserves Statement (2), and it is clear that Statements (3), (4) are preserved under sufficiently small perturbations. So the desired result would follow.

Now we verify Statements (2)-(4) for the functions $g_i$ above.
By the definition of $h_i$, we know that $g_i\ge 0$ on $P_i$, so $P_i\subset  B_{x_i}(\rho_i)$. This verifies Statement (3). It also follows from the definitions that $x\in P_{i_0}$ if and only if $\max_i\{g_i(x)\}\ge 0$ and the maximum is realized by $i=i_0$. So 
\[
\cup_i P_i = \cup B_{x_i}(\rho_i),
\]
which verifies Statement (4). It remains to verify Statement (2).

Suppose $h_i(x)=0$, then either $x\in \partial B_{x_i}(\rho_i)$, or $x\in  B_{x_i}(\rho_i)$ and $g_i=g_j$ for some $j\neq i$. Therefore, we only need to verify the $\pi/4$-angle property for the directional derivatives of $g_i$ and $g_i-g_j$; for the latter case,  the zero point is in $B_{x_i}(\rho_i)$. The directional derivative bound for $g_i$ is obvious, because the ray from the center of a ball is perpendicular to the boundary of the ball. For the second case, let $x$ be the zero point of $g_i-g_j$ on the boundary of $P_i$. Note that the hypersurface $g_i=g_j$ is a hyperboloid $H$ with foci $x_i$ and $x_j$, and by an elementary property of hyperboloids, its tangent plane at $x\in H$ is the angle bisector of $\angle x_ixx_j$.  Since $g_i(x)=g_j(x)\ge 0$, we have $x\in B_{x_i}(\rho_i)\cap B_{x_j}(\rho_j)$. Since we also know $|x_i-x_j|\ge \max\{\rho_i,\rho_k\}$, a straightforward elementary geometry argument shows $\angle x_ixx_j\ge 2\pi/3$. Therefore, the angle between $\overrightarrow{x_ix}$ and $T_x H$ is at least $\pi/3$. Since $\pi/3>\pi/4$ and $g_i$ is smooth, the desired estimate on directional derivatives follows. 
\end{proof}

\subsection{Proof of Proposition \ref{prop:4d-pl-ball}}
We can now finish the proof of Proposition \ref{prop:4d-pl-ball}.
Take $d\in (0,1)$ so that $f$ is PL outside of $I_d^4$. Cover $I_d^4$ by $P_1,\dots,P_k$ as given by Lemma \ref{lem:tessellation}, and let $g_i$, $x_i$, $\rho_i$, $\omega$ be given accordingly.
  Let $H=f(I^4)$. 
  Let $u_i = g_i\circ f^{-1}$. We will view $u_i$ and $g_i$ as the same function under different bi-DC charts. 
  We perturb the functions $g_1,\dots,g_k$ in two steps to obtain a cellular decomposition of $H$ with controlled topology:

  \step{1} Apply a PL perturbation with small Lipschitz norm to $u_1,\dots,u_k$ so that every subset of the perturbed maps in $\{u_i'\}_i\cup \{u_i'-u_j'\}_{i<j}$ is Clarke transverse on $H$. The existence of such perturbations follows from applying Proposition \ref{prop:generic-clarke} on neighborhoods of zero points and using PL cutoff functions to glue the perturbations together. Let $g_i' = u_i'\circ f$. Then $g_i'$ are perturbations of $g_i$ by functions with small Lipschitz norms. Let $h_i' = \min\{g_i',\min_{j\neq i} (g_i'-g_j')\}$, then by Remark \ref{rmk:theta-star-shape-Lip-open}, when the perturbations are sufficiently small, the function $h_i'$ defines a $(\pi/4)$-star-shaped domain $P_i'\subset \mathring{B}_{x_i}(2\rho_i)$ with center $x_i$. Since Clarke transversality is an open condition, we may further require that all subsets of $\{g_i'-g_j'\}_{0\le i<j\le k}\cup \{g_i'\}_{1\le i\le k}$ are Clarke transverse, so all the $P_i'$ and their intersections are bi-DC manifolds with boundary. By Corollary \ref{cor:intersections}, when the perturbations are sufficiently small, the domains $P_i'$ and their intersections are bi-DC homeomorphic to the corresponding $P_i$ and their intersections.

  Let $v'_i = \min\{u_i',\min_{j\neq i} (u_i'-u_j')\}$. 
  Let $Q_i' = f(P_i') = \{x\in H\mid v'\ge 0\}$. By Statement (3) of Lemma \ref{lem:tessellation}, the function $v_i'$ defines an $\omega$-star-shaped domain.

  \step{2} Mollify $u_1',\dots,u_k'$ on $H$ near their zeros so that they become smooth. This perturbation may not be small in the Lipschitz norm, but it can be made small with respect to the topology $\DC_{Cl}$ (Definition \ref{def:topology-DC}). As a consequence, the Clarke transversality condition is preserved under this perturbation (Remark \ref{rmk_clarke_submersion_open}). Let $u_1'',\dots,u_k''$ be the perturbed functions, and let 
  \[
v''_i = \min\{u_i'',\min_{j\neq i} (u_i''-u_j'')\},
  \]
  \[
    Q_i'' = \{x\in H\mid v''\ge 0\}.
  \]
  By Corollary \ref{cor:intersections}, when the perturbation is sufficiently small, we have that $Q_i''$ is bi-DC homeomorphic to $Q_i'$, and the intersections of $Q_i''$ are also bi-DC homeomorphic to the corresponding intersections of $Q_i'$. Since $u_i''$ and $u_i''-u_j''$ are smooth near zero points and have transverse zero loci, the set $Q_i''$ is a smooth manifold with corners in $\R^n$. The mollification locally averages the directional derivatives, so the function $v''_i$ defines a $(\omega/2)$-star-shaped domain when the perturbation is sufficiently small. As a result, $Q_i''$ is a $(\omega/2)$-star-shaped domain with center $f(x_i)$. Therefore, $Q_i''$ is piecewise-smooth homeomorphic to the standard ball $B^4$.

  Let $P_0$ be the closure of $I^4\setminus (\cup_{i=1}^k P_i)$, let $Q_0$ be the closure of $H\setminus (\cup_{i=1}^k Q_i)$, and define $P_0'$, $Q_0'$, $Q_0''$ analogously. Since $f$ is already PL on a neighborhood of $P_0$, by the analogous property to Corollary \ref{cor:intersections} in the piecewise-smooth category, we know that $P_0$ is piecewise-smooth homeomorphic to $Q_0''$. The sets $P_1,\dots,P_k$ are smooth manifolds with corners that define a cellular decomposition of $I^4$ relative to $P_0$. Similarly, the sets $Q_1'',\dots,Q_k''$ are smooth manifolds with corners that define a cellular decomposition of $H$ relative to $Q_0''$. 
  It is known that piecewise-smooth structures are equivalent to PL structures, so the piecewise-smooth cellular structures induce PL cellular structures on $I^4$ and $\Ima(f)$, which agree with their PL structures as subspaces of $\R^4$.
  The two PL cellular structures are bi-DC equivalent. By Section \ref{sec:handle-smoothing-other-indices}, in dimensions $3$ or below, every bi-DC homeomorphism is bi-DC isotopic to a PL homeomorphism. Therefore, the attaching maps of the two cellular structures are also PL equivalent, so $H$ and $I^4$ are PL homeomorphic. 
\qed

\bibliographystyle{alpha}
\bibliography{references}

@article{Clarke1976,
  author  = {Clarke, F. H.},
  title   = {On the inverse function theorem},
  journal = {Pacific Journal of Mathematics},
  volume  = {64},
  number  = {1},
  pages   = {97--102},
  year    = {1976},
  doi     = {10.2140/pjm.1976.64.97}
}

@article{FuPokornyRataj2017,
  author  = {Fu, Joseph H. G. and Pokorn{\'y}, Du{\v s}an
             and Rataj, Jan},
  title   = {Kinematic formulas for sets defined by
             differences of convex functions},
  journal = {Advances in Mathematics},
  volume  = {311},
  pages   = {796--832},
  year    = {2017},
  doi     = {10.1016/j.aim.2017.03.003},
  eprint  = {1505.03388},
  archivePrefix = {arXiv},
  url     = {https://doi.org/10.1016/j.aim.2017.03.003}
}

@article{VeselyZajicek1989,
  author  = {Vesel{\'y}, Libor and Zaj{\'i}{\v c}ek, Lud{\v e}k},
  title   = {Delta-convex mappings between {Banach} spaces and applications},
  journal = {Dissertationes Mathematicae},
  volume  = {289},
  year    = {1989},
  pages   = {1--48},
  mrnumber = {1016045},
  zbl     = {0685.46027},
  url     = {https://pldml.icm.edu.pl/pldml/element/bwmeta1.element.zamlynska-f664bd7a-845c-42c8-b543-2b96d75206ba}
}

@book{Bourbaki04,
  author    = {Bourbaki},
  title     = {Functions of a Real Variable: Elementary Theory},
  series    = {Elements of Mathematics},
  publisher = {Springer-Verlag},
  address   = {Berlin, Heidelberg},
  year      = {2004},
  note      = {Translated from the French by Philip Spain},
  doi       = {10.1007/978-3-642-59315-4}
}

@misc{Per95,
  author       = {Perelman, G.},
  title        = {{DC} structure on {Alexandrov} space},
  howpublished = {\href{https://anton-petrunin.github.io/papers/alexandrov/Cstructure.pdf}{Preprint}},
  year         = {1995}
}

@article{Kap07,
  author  = {Kapovitch, Vitali},
  title   = {{Perelman}'s stability theorem},
  journal = {Surveys in Differential Geometry},
  volume  = {11},
  pages   = {103--136},
  year    = {2007},
  doi     = {10.4310/SDG.2006.v11.n1.a5},
  note    = {\href{https://doi.org/10.4310/SDG.2006.v11.n1.a5}{doi:10.4310/SDG.2006.v11.n1.a5}}
}

@book{Roc70,
  author    = {Rockafellar, R. Tyrrell},
  title     = {Convex Analysis},
  series    = {Princeton Mathematical Series},
  volume    = {28},
  publisher = {Princeton University Press},
  address   = {Princeton, NJ},
  year      = {1970}
}

@book{ClassicSmoothing,
  author    = {Munkres, James R.},
  title     = {Elementary Differential Topology},
  edition   = {Revised},
  series    = {Annals of Mathematics Studies},
  number    = {54},
  publisher = {Princeton University Press},
  address   = {Princeton, NJ},
  year      = {2016},
  isbn      = {9781400882656}
}

@misc{CGZ26,
  author        = {Cristofaro-Gardiner, Dan and Zhang, Boyu},
  title         = {Topological symplectic manifolds and bi-{L}ipschitz structures},
  howpublished  = {\href{https://arxiv.org/abs/2603.07731}{arXiv:2603.07731}},
  year          = {2026},
  eprint        = {2603.07731},
  archivePrefix = {arXiv}
}
\end{document}